\documentclass[12pt,final]{amsart}
\usepackage[utf8]{inputenc}
\usepackage[T1]{fontenc}
\usepackage{lmodern}
\usepackage{amsmath,amssymb,amsthm,mathtools}
\usepackage[margin=1in]{geometry}
\usepackage{mathrsfs}
\usepackage[expansion=false]{microtype}
\usepackage[shortlabels]{enumitem}
\usepackage[colorlinks=true,linkcolor=blue,citecolor=blue,urlcolor=blue]{hyperref}
\hypersetup{pdftitle={The anisotropic Calder\'on problem for quasilinear elliptic equations with local data},pdfauthor={}}
\numberwithin{equation}{section}
\allowdisplaybreaks[2]
\mathtoolsset{showonlyrefs}
\newtheorem{theorem}{Theorem}[section]
\newtheorem{lemma}[theorem]{Lemma}
\newtheorem{proposition}[theorem]{Proposition}
\newtheorem{corollary}[theorem]{Corollary}
\theoremstyle{definition}

\newtheorem{remark}[theorem]{Remark}
\newcommand{\R}{\mathbb R}
\newcommand{\C}{\mathbb C}

\newcommand{\para}[1]{\vspace{3mm}\noindent\textbf{#1.}}
\newcommand{\cH}{\mathcal H}
\newcommand{\cL}{\mathcal L}
\newcommand{\cJ}{\mathcal J}
\newcommand{\dd}{\,dV_g}

\newcommand{\N}{\mathbb N}

\newcommand{\ii}{\mathsf{i}}
\DeclareMathOperator{\Div}{div}
\DeclareMathOperator{\tr}{tr}
\DeclareMathOperator{\Sym}{Sym}
\DeclareMathOperator{\supp}{supp}
\DeclareMathOperator{\Span}{span}

\DeclareMathOperator{\sympart}{sym}
\DeclareMathOperator{\skewpart}{skew}
\newcommand{\Id}{\mathrm{Id}}
\newcommand{\cA}{\mathcal A}
\newcommand{\cP}{\mathcal P}
\newcommand{\cU}{\mathcal U}
\newcommand{\MG}{M_\Gamma}
\newcommand{\Sden}{\mathsf S}
\newcommand{\Bden}{\mathsf B}

\title[The anisotropic Calder\'on problem with local data] {The anisotropic Calder\'on problem for quasilinear elliptic equations with local data}

\author[Y.-H. Lin]{Yi-Hsuan Lin}
\address{Department of Applied Mathematics, National Yang Ming Chiao Tung University, Hsinchu, Taiwan \& Faculty of Mathematics, University of Duisburg-Essen, Essen, Germany}
\email{yihsuanlin3@gmail.com}

\date{}
\begin{document}
	\raggedbottom

\begin{abstract}
	We study the anisotropic Calder\'on problem for quasilinear elliptic equations of the form $\Div_g J(x,u,du)=0$ on a smooth compact connected Riemannian manifold $(M,g)$ of dimension $n\ge3$. We assume that $J$ is smooth near the zero section, $J(x,s,0)=0$ and $D_pJ(x,0,0)=g^{-1}$. From the local Dirichlet-to-Neumann map on any nonempty open boundary patch $\Gamma$, we determine both $g$ and $J$ up to gauge. On the triples $(x,u(x),du(x))$ attained by small solutions over $M^\circ\cup\Gamma$, we characterize the gauge by changes of variables $(x,u)\mapsto(F(x,u),T(x,u))$ and terms affine in $du$ whose divergence in $M^\circ$ and normal flux on $\Gamma$ vanish along solution graphs. A key ingredient is the $L^2$ density of tensor products of three harmonic gradients symmetrized in two factors, with boundary values supported in $\Gamma$. As an application, the second and fourth variations of the area of minimal graphs in the warped product $(M\times\R,h+\varphi^2\,dt^2)$ determine $h$ and $\varphi$ up to a common diffeomorphism fixing $\Gamma$. We also resolve the 2005 conjecture on anisotropic quasilinear conductivities in the smooth symmetric case. If the first two linearizations on $\Gamma$ agree at every constant boundary value, a single diffeomorphism fixing $\Gamma$ identifies the two conductivities for all values of $u$.
\end{abstract}

	\maketitle
	\begingroup
	\footnotesize
	\linespread{0.86}\selectfont
	\tableofcontents
	\endgroup

\section{Introduction}\label{sec:intro}

We study the anisotropic Calder\'on problem of recovering the Riemannian metric $g$ and the nonlinearity $J$ in the quasilinear equation $\Div_g J(x,u,du)=0$ from local boundary measurements. When $J$ depends on both $u$ and $du$, the usual diffeomorphism gauge extends to changes of coordinates of the form $x\mapsto F(x,u(x))$.

For the anisotropic conductivity equation $\Div(A(x,u)\nabla u)=0$, we prove that the change of coordinates can be chosen independently of $u$, as conjectured for full boundary data in \cite[Conjecture~1]{Sun05}. Here $A$ is smooth, symmetric and uniformly elliptic on $\overline\Omega\times\R$, where $\Omega\subset\R^n$ is a smooth bounded domain and $n\ge3$. For boundary values $r+f$ with $r\in\R$ and $f\in C_c^\infty(\Gamma)$, it suffices to know the first two derivatives at $f=0$ of the flux on an arbitrary nonempty open patch $\Gamma\subset\partial\Omega$ for each $r$ (Corollary~\ref{cor:constantA}).

Let $(M,g)$ be a smooth compact connected Riemannian manifold of dimension $n\ge3$ with smooth boundary $\partial M$, and let $\Gamma\subset\partial M$ be nonempty and open. Write $M^\circ$ for the interior of $M$ and $\MG=M^\circ\cup\Gamma$. Consider a smooth map $J(x,s,p)\in T_xM$ defined near the zero section of $\R\oplus T^*M$, where $s\in\R$ and $p\in T_x^*M$ represent the value and differential of $u$ at $x$, respectively. We assume that
\begin{equation}\label{normal}
	J(x,s,0)=0,\quad D_pJ(x,0,0)[\xi]=\xi^\sharp
\end{equation}
for all sufficiently small $s$ and all $\xi\in T_x^*M$, where $\xi^\sharp=g^{-1}\xi$. For $k\in\N=\{1,2,\ldots\}$, $D_p^kJ$ denotes the $k$th derivative in $p$ at fixed $(x,s)$. In particular, $\partial_s^kJ(x,0,0)=0$. We impose no symmetry on $D_pJ$ away from $(s,p)=(0,0)$.

Fix $0<\alpha<1$ and extend functions in $C_c^\infty(\Gamma)$ by zero to $\partial M$. For $\epsilon>0$ sufficiently small and $f\in\cU_\epsilon:=\{f\in C_c^\infty(\Gamma):\|f\|_{C^{2,\alpha}(\partial M)}<\epsilon\}$, the Dirichlet problem
\begin{equation}\label{pde}
	\begin{cases}
		\Div_g J(x,u,du)=0 & \text{in }M^\circ,\\
		u=f & \text{on }\partial M
	\end{cases}
\end{equation}
has a unique solution $u_f$ in a fixed neighborhood of $0$ in $C^{2,\alpha}(M)$ (see Section~\ref{sec:recovery}). Write $X^\flat=g(X,\cdot)$ and $\nabla_g u=(du)^\sharp$. We define the local Dirichlet-to-Neumann (DN) map $\Lambda_{g,J}^\Gamma:\cU_\epsilon\to\operatorname{Dens}(\Gamma)$ by
\begin{equation}\label{eq:DN}
	\langle\Lambda_{g,J}^\Gamma(f),h\rangle:=\int_\Gamma h\,\nu^\flat(J(x,u_f,du_f))\,dS_g,\quad h\in C_c^\infty(\Gamma),
\end{equation}
where $\nu$ is the outward unit normal, $dS_g$ is the Riemannian boundary density and $\operatorname{Dens}(\Gamma)$ denotes the space of smooth densities on $\Gamma$ with the pairing $\langle\lambda,h\rangle=\int_\Gamma h\lambda$. We denote by $D^k\Lambda_{g,J}^\Gamma(f)$ the $k$th derivative of the local DN map at $f$ along directions in $C_c^\infty(\Gamma)$. By \eqref{normal}, the first linearization $D\Lambda_{g,J}^\Gamma(0)$ coincides with the local DN map for the Laplace--Beltrami operator $\Delta_g=\Div_g\nabla_g$. The Riemannian manifold $(M,g)$ is determined up to an isometry fixing $\Gamma$ by \cite{CFKU}. We are left with the inverse problem of determining $J$ on a known Riemannian manifold.

Already at the second linearization, the two coefficients $\partial_sD_pJ(x,0,0)$ and $D_p^2J(x,0,0)$ appear in the same integral identity. A change of coordinates depending on the solution can generate both coefficients even from the linear equation $\Delta_g u=0$ without changing the local DN map. To understand the role of each coefficient, we first consider the case $J=J(x,p)$. Let
\begin{equation}\label{eq:harmonic}
	\cH_\Gamma:=\left\{u\in C^\infty(M):\,\Delta_g u=0\text{ in }M^\circ,\ u|_{\partial M}\in C_c^\infty(\Gamma)\right\}.
\end{equation}
For $u,v,w\in\cH_\Gamma$ with boundary traces $h,f_1,f_2$, respectively, integration by parts and the second linearization of \eqref{pde} give
\[
\langle D^2\Lambda_{g,J}^\Gamma(0)[f_1,f_2],h\rangle=\int_M du(D_p^2J(x,0)[dv,dw])\dd,
\]
where $dV_g$ is the Riemannian volume density. The term involving the second variation of the solution vanishes since $u$ is harmonic and the second variation has zero boundary trace.

The tensor $D_p^2J(x,0)$ is symmetric in the last two indices. For fixed $u$, the above identity involves the pairing of a symmetric two-tensor with the products $dv\otimes dw$. The resulting inverse problem is precisely the linearized anisotropic Calder\'on problem, which has a nontrivial kernel arising from infinitesimal changes of coordinates even for full boundary data \cite{CF23,CFKU,Sh09}. Can the contractions of a nonzero three-tensor with $du$ belong to this kernel for every $u\in\cH_\Gamma$? Our first result shows that varying $u$ removes the entire kernel. Write $\Sym^2 TM$ for the bundle of symmetric contravariant two-tensors.

	\begin{theorem}[Products of three gradients]\label{thm:three}
		Let $\dim M\ge3$ and let $\Gamma\subset\partial M$ be nonempty and open. Suppose $\mathsf T\in L^2(M;TM\otimes\Sym^2 TM)$ satisfies
		\begin{equation}\label{eq:three}
			\int_M \mathsf T(du,dv,dw)\dd=0\quad\text{for all }u,v,w\in\cH_\Gamma.
		\end{equation}
		Then $\mathsf T=0$ almost everywhere (a.e.) in $M$.
	\end{theorem}

	For $J=J(x,p)$, Theorem~\ref{thm:three} and the second linearization identity determine $D_p^2J(x,0)$ once the metric is known. The same density result suffices to recover all higher order Taylor coefficients. Indeed, suppose $D_p^\ell J(x,0)$ is known for $1\le\ell<k$. After subtracting the contributions of the lower order terms, the $k$th linearization determines
	\[
	\int_M dw(D_p^kJ(x,0)[du_1,\ldots,du_k])\dd
	\]
	for all $u_1,\ldots,u_k,w\in\cH_\Gamma$. Fixing $u_3,\ldots,u_k$ reduces the problem to Theorem~\ref{thm:three}. Since the differentials of functions in $\cH_\Gamma$ span the cotangent space at every interior point by Lemma~\ref{lem:jets}, we recover $D_p^kJ(x,0)$ throughout $M$ by smoothness.
	
	For $j=1,2$, let $(M_j,g_j)$, $\Gamma_j$ and $J_j$ satisfy the preceding assumptions. Given a diffeomorphism $\iota:\Gamma_1\to\Gamma_2$, we compare the local DN maps by setting
	\[
	\langle(\iota^*\Lambda_{g_2,J_2}^{\Gamma_2})(f),h\rangle
	=\langle\Lambda_{g_2,J_2}^{\Gamma_2}(f\circ\iota^{-1}),h\circ\iota^{-1}\rangle
	\]
	for $f,h\in C_c^\infty(\Gamma_1)$ with $f$ and $f\circ\iota^{-1}$ sufficiently small in the respective $C^{2,\alpha}$ norms. For the linearizations, each input is composed with $\iota^{-1}$. If $\Phi:M_1\to M_2$ is a diffeomorphism extending $\iota$, the change of variables formula gives $\Lambda_{\Phi^*g_2,\Phi^*J_2}^{\Gamma_1}=\iota^*\Lambda_{g_2,J_2}^{\Gamma_2}$, where
	\begin{equation}\label{eq:pullback}
		(\Phi^*J_2)(x,s,p)=(d\Phi_x)^{-1}J_2(\Phi(x),s,(d\Phi_x)^{-t}p)
	\end{equation}
	and $-t$ denotes the inverse transpose. We omit the variable $s$ when $J$ is independent of $s$.
	
	\begin{theorem}[Recovery of the Taylor coefficients of $J(x,p)$]\label{thm:current}
		Let $J_j=J_j(x,p)$ on $M_j$, $j=1,2$. Fix $N\in\N$, $N\ge2$. Suppose $\dim M_1=\dim M_2=n\ge3$ and
		\begin{equation}\label{eq:data}
			D^k\Lambda_{g_1,J_1}^{\Gamma_1}(0)=\iota^*D^k\Lambda_{g_2,J_2}^{\Gamma_2}(0),\quad 1\le k\le N.
		\end{equation}
		Then $\iota$ extends to a unique isometry $\Phi:(M_1,g_1)\to(M_2,g_2)$ satisfying
		\begin{equation}\label{eq:current}
			D_p^kJ_1(x,0)=D_p^k(\Phi^*J_2)(x,0),\quad x\in M_1,\quad 2\le k\le N.
		\end{equation}
		The isometry $\Phi$ is determined by the first linearization alone.
	\end{theorem}

	\begin{corollary}\label{cor:analytic}
		Let $J_j=J_j(x,p)$ be as in Theorem~\ref{thm:current}. If the local DN maps agree under $\iota$ near $f=0$, the unique isometry $\Phi$ extending $\iota$ satisfies \eqref{eq:current} for all $k\ge2$. If, in addition, $J_j(x,\cdot)$ is real analytic for $|p|_{g_j}<r$ at every $x\in M_j$, then $J_1=\Phi^*J_2$ for $|p|_{g_1}<r$.
	\end{corollary}

	Without analyticity, the local DN map still determines $J(x,p)$ near $p=0$ over $M_1^\circ\cup\Gamma_1$ up to the same isometry (see Corollary~\ref{cor:independent}).

	For minimal graphs in $(M\times\R,h+\varphi^2\,dt^2)$ with $\varphi>0$, the second variation of area determines only $\varphi^{4/(n-2)}h$. The fourth variation separates $h$ and $\varphi$ up to a common diffeomorphism fixing $\Gamma$ (see Corollary~\ref{cor:minimal}).

	\para{The gauge for $J(x,u,du)$} When $J$ also depends on $s$, even the quadratic terms need not be determined separately. If the first linearizations agree under $\iota$, we pull back $J_2$ by the resulting isometry $\Phi$ and work on $(M,g)=(M_1,g_1)$ with $\Gamma=\Gamma_1$. Write $\Lambda_J^\Gamma=\Lambda_{g,J}^\Gamma$ and denote by $u_{j,f}$ the solution of \eqref{pde} for $J_j$.

	A \emph{gauge} is a transformation of $J$ preserving the local DN map near zero. Let $F_s(x)=F(x,s)$ be a smooth family of diffeomorphisms of $M$ for small $|s|$, with $F_0=\Id$ and $F_s|_\Gamma=\Id$. We also allow $F_s$ to act on a fixed closed extension of $M$, extending $g$ and $J$ smoothly so that \eqref{normal} holds. Even if $F_s$ moves the unobserved boundary, $\Psi_u(x)=F(x,u(x))$ fixes $\partial M$ pointwise since $u=0$ on $\partial M\setminus\Gamma$. Set $D=d_xF+\partial_sF\otimes p$, so that $D=d\Psi_u(x)$ at $(s,p)=(u(x),du(x))$. Define
	\begin{equation}\label{graph}
		J^F(x,s,p)=(\operatorname{Jac}_g D)D^{-1}J(F(x,s),s,D^{-t}p),
	\end{equation}
	where $\operatorname{Jac}_g D=\mu(F(x,s))|\det D|/\mu(x)$ for $dV_g=\mu\,dx$ and $\mu=\sqrt{\det(g_{ij})}$. On the graph of $u$ we have $\Psi_u^*dV_g=(\operatorname{Jac}_g D)dV_g$. Proposition~\ref{prop:exact} gives $\Lambda_{J^F}^\Gamma=\Lambda_J^\Gamma$ near $f=0$.

	The second gauge is $J\mapsto J+K(x,s)p$, where $K(\cdot,s):T^*M\to TM$ is a smooth family of bundle maps satisfying
	\begin{equation}\label{eq:skew}
		K^t=-K,\quad \Div_x K=0,\quad \nu^\flat K|_\Gamma=0,\quad K(x,0)=0.
	\end{equation}
	Here $\eta(K^t\xi)=\xi(K\eta)$, $(\nu^\flat K)p=\nu^\flat(Kp)$ and $(\Div_x K)^j=\mu^{-1}\sum_i\partial_i(\mu K^{ij})$ at fixed $s$. Since both $K$ and $\partial_sK$ are skew-symmetric, their contractions with the Hessian of $u$ and $du\otimes du$, respectively, vanish. The added term has divergence $du(\Div_x K(x,u))=0$ and zero normal flux on $\Gamma$.

	\phantomsection\label{def:taylor}For each $m\in \N \cup \{0\}$, let $t_mJ$ denote the Taylor polynomial of $J$ in $(s,p)$ at $(0,0)$ through degree $m$,
	\[
	(t_mJ)(x,s,p):=\sum_{\ell=0}^m\frac{1}{\ell!}\partial_\tau^\ell J(x,\tau s,\tau p)|_{\tau=0}.
	\]
	By \eqref{normal}, $t_1J=p^\sharp$. For $m\in\N$, $t_mJ-t_{m-1}J$ is homogeneous of degree $m$.

	\begin{theorem}[The gauge at finite order]\label{thm:finite}
		Fix $N\in\N$, $N\ge2$. The linearizations at zero agree through order $N$ if and only if there exist a family $F$ as in \eqref{graph} and a polynomial $K(x,s)=\sum_{\ell=1}^{N-1}s^\ell K_\ell(x)$ satisfying \eqref{eq:skew} such that
		\begin{equation}\label{eq:finite}
			t_N(J_2^F)=t_N(J_1+Kp)\quad\text{on }M.
		\end{equation}
		When \eqref{eq:finite} holds, $J_1$ and $J_2$ determine $K$ and the derivatives of $F(x,\cdot)$ at zero through order $N-1$ on $M$. If $D_pJ_j(x,s,0)$ is symmetric for $j=1,2$ and all small $s$, then $K=0$. If $D_pJ_j(x,s,p)$ is symmetric for $j=1,2$ and all small $(s,p)$, then $t_NJ_1=t_NJ_2$.
	\end{theorem}

	By continuity, \eqref{eq:finite} holds up to $\partial M$ independently of the extensions of $g$ and $J_j$. For $J(x,s,p)=(1+p(X))p^\sharp+sAp$, with $X$ a smooth vector field and $A$ a smooth symmetric contravariant two-tensor, the first two linearizations determine both $X$ and $A$ up to the initial isometry (Section~\ref{sec:AX}).

	\para{Recovery near the zero section}\phantomsection\label{sec:smoothintro} The maps $p^\sharp$ and $(1+e^{-1/s^2})p^\sharp$, with the exponential extended by zero at $s=0$, differ arbitrarily close to the zero section but give identical linearizations at zero of all orders by Lemma~\ref{lem:comparison}. We now use the local DN map on $\cU_{\epsilon_0}$ for some $\epsilon_0>0$.

	\begin{theorem}[Recovery of a smooth nonlinearity]\label{germ}
		Suppose the local DN maps agree near $f=0$. Then there exist $F$ as in \eqref{graph} and a smooth $K$ satisfying \eqref{eq:skew} near $\MG\times\{0\}$ such that
		\begin{equation}\label{simple}
			J_2^F(x,s,p)=J_1(x,s,p)+K(x,s)p
		\end{equation}
		in a neighborhood of the zero section over $\MG$. If $D_pJ_j(x,s,0)$ is symmetric for $j=1,2$ and all small $s$, then $K=0$ near $\MG\times\{0\}$.
	\end{theorem}

	The neighborhood is uniform over compact subsets of $\MG$. For full data, $F_s$ can be chosen to fix $\partial M$ pointwise and \eqref{simple} also suffices for equality of the DN maps. For partial data the Taylor identities hold on all of $M$, but the neighborhood may shrink at the unobserved boundary even for $J_j$ real analytic in $(s,p)$.

	For each $J$, the triples $(x,u_f(x),du_f(x))$ with $x\in\MG$ and $f\in\cU_\epsilon$ form the \emph{attainable set}. Theorem~\ref{attain} characterizes equality of the local DN maps in terms of the restrictions of $J_1$ and $J_2$ to their respective attainable sets. The change of variables takes the form $(x,s)\mapsto(F(x,s),T(x,s))$, and an affine function of $p$ with zero divergence along solution graphs and zero normal flux on $\Gamma$ replaces $Kp$ in \eqref{simple}. Even when $D_pJ$ is symmetric, one may need $T(x,s)\ne s$.

	A value $s$ attained at $x$ need not be attained there with $du_f(x)=0$. Near a compact subset of $\partial M\setminus\overline\Gamma$, put $t=d_g(x,\partial M)$. For $f\in\cU_\epsilon$, the sharp bound $|u_f(x)|\le C\epsilon t$ improves to $C\epsilon t^3$ if $\partial_tu_f(x)=0$. We prove that $T(x,s)=s$ for $|s|<c\epsilon t^3$ and that the exponent is optimal (Theorem~\ref{thm:size} and Section~\ref{sec:sharp}). If $J_j$ are real analytic in $p$ on a common ball, \eqref{simple} holds for $|s|<c\epsilon t$ and $|p|_g<r_0$, with $c,r_0>0$ independent of $t$ and $\epsilon$ (Corollary~\ref{cor:linear-range}).

	\subsection{Related results and motivation}

	For smooth isotropic conductivities in Euclidean domains of dimension $n\ge3$, the inverse conductivity problem \cite{Cal80} was solved in \cite{SU87}. Early uniqueness results for the anisotropic problem \cite{LU89} concern real analytic metrics \cite{LTU,LU01} and prescribed conformal classes \cite{DKSU,DKLS}. See \cite{LLS} for the Poisson embedding and \cite{Lin26,MS26} for local rigidity at Euclidean and conformally Euclidean metrics. On a fixed manifold, local data determine a smooth metric up to isometry \cite{Patch}. The problem in \cite{Conn} is to recover both a metric and a unitary connection on the trivial rank-two bundle from measurements on a proper boundary patch.

	For $\Delta_g u+qu^m=0$, $m\in\N$, $m\ge2$, the $m$th linearization pairs $q$ with $m+1$ harmonic factors. On transversally anisotropic manifolds four factors suffice for $q\in C^1(M)$ \cite{LLLS}. For $m=2$ only three factors occur. With a known linear potential, linearization through order four recovers $q$ under the geodesic hypothesis in \cite{FLL23}. Holomorphic nonlinearities are studied in \cite{FO}. Partial data results include the recovery of Taylor coefficients \cite{LLLSp} and the treatment of quadratic gradient terms \cite{KU}.

	With local data on smooth bounded Euclidean domains, products of two harmonic functions and scalar products of their gradients each span a dense subspace of $L^1$ \cite{DSFKSU,KU}. On $(M,g)$ both spans are dense in $L^2(M)$ by \cite{CFKU}. For the linearized problem with a potential, \cite{Dklls} treats transversal singularities. Density in an analytic background was proved in \cite{BLU}.

	Products of three gradients enter the recovery of quadratic terms in \cite{KN}. In Euclidean space, \cite{CF21} treats compactly supported $L^1$ three-tensors symmetric in two indices, using functions harmonic in a fixed bounded neighborhood of the support. For a coupled quasilinear system, see \cite{CF23}. In \cite{Jin}, two solutions of a linearized equation and one of its transpose determine the boundary jets on $\Gamma$ of a smooth three-tensor density symmetric in the two input indices. Theorem~\ref{thm:three} determines an $L^2$ three-tensor throughout $M$ with all three traces supported in $\Gamma$.

	In \cite{MU,Shankar} the coefficient $a$ in $J=a(x,s,p)p^\sharp$ is independent of $x$. With spatial dependence, \cite{CFKKU} treats holomorphic conductivities in Euclidean domains of dimension $n\ge3$, and \cite{CJ} recovers Taylor coefficients at $(s,0)$ on a known conformally transversally anisotropic manifold with simple transversal factor. The partial data result in \cite{KKU} allows dependence on one prescribed component of the gradient. In dimension two, \cite{LW,WZ} assume agreement of the boundary jets. For minimal graphs and minimal surfaces in dimension three, see \cite{CLLO,CLLT,CLT}.

	Earlier results on the quasilinear conductivity equation cover scalar conductivities \cite{Sun96} and anisotropic conductivities in the plane or, under additional geometric hypotheses, in the real analytic case for $n\ge3$ \cite{SU97}. See also \cite{Sun03} for the related inhomogeneous conformal Killing equation in the plane. For $J(x,s,p)dV_g=\sigma(x,s)p$ with $\sigma$ a symmetric positive definite tensor density, linearization at $u=r$ determines $\sigma(\cdot,r)$ up to a diffeomorphism $\Phi_r$. As pointed out in \cite{Sun05}, the difficulty is to recover $\partial_s\sigma(\cdot,r)$ in the same coordinates. After pullback by $\Phi_r$, Corollary~\ref{cor:observable} gives precisely this recovery from the second linearization since $D_p^2J=0$.

	For Euclidean domains with real analytic boundary, \cite{Jin} uses measurements near every constant. Under spatial and gradient analyticity and translation covariance of the solution map, the ambiguity consists of a fixed change of coordinates and an additive term with zero divergence and zero measured flux. Without translation covariance the identification can depend on the constant background, even for analytic $J$ elliptic near $p=0$. In \eqref{pde} the trace vanishes on $\partial M\setminus\Gamma$, so for $\Gamma\ne\partial M$ the only admissible constant solution is zero.

	For semilinear equations, the extremal solution values in \cite{IS94} delimit the range of recovery. Linearization near a common solution yields local uniqueness \cite{JNSlow,JNS}. In \eqref{pde}, linearization at $u_{1,f}$ gives a diffeomorphism $\Phi_f$ that may depend on all of $f$. If two solutions agree at an interior point, must the corresponding diffeomorphisms agree there?

	\subsection{Ideas of the proofs}

	If $q\in L^2(M)$ is orthogonal to all $uvw$ with $u,v,w\in\cH_\Gamma$, fix $u$ with nonnegative, nonzero trace. Density of the products $vw$ gives $qu=0$, so $q=0$ since $u>0$ in $M^\circ$. In \eqref{eq:three}, fixing $u$ leaves a symmetric two-tensor $\mathsf T(du,\cdot,\cdot)$. By \cite{CFKU} the corresponding metric variation is a Lie derivative $\cL_{X_u}g$ with $X_u|_\Gamma=0$. The field $X_u$ may depend on $u$ globally, whereas $\cL_{X_u}g$ depends pointwise and linearly on $du$.

	The product rule $\cL_{uY}g=du\otimes Y^\flat+Y^\flat\otimes du+u\cL_Yg$ suggests a converse. If $\cL_{X_u}g$ depends pointwise and linearly on $(u,du)$ for every $u\in\cH_\Gamma$ and $X_u|_\Gamma=0$, Proposition~\ref{prop:principal} gives $\cL_{X_u}g=\cL_{uY}g$ for a single field $Y$ vanishing on $\Gamma$. In \eqref{eq:three} the coefficient of $u$ is zero, so $\cL_Yg=0$. A Killing field vanishing on $\Gamma$ is zero.

	For $L^2$ coefficients, $D^2X_u$ need only be a distribution. We differentiate three times and project out $D^4X_u$. Further differentiation produces higher tensor powers of a null covector $\zeta$ but leaves at most two derivatives on $X_u$. Prescribing harmonic jets gives locally square integrable combinations of these derivatives whose images lie in a fixed finite-dimensional space independent of $\zeta$. Linear independence of high tensor powers in distinct directions yields the range condition in Lemma~\ref{lem:null}.

	For $J(x,s,p)$ the term $u\cL_Yg$ accounts for the coupling in \eqref{eq:gauge}. Once the lower order coefficients agree, equality of the $k$th linearizations gives $\int_M dw(H(x,u,du))\dd=0$ for $H=t_k(J_1-J_2)$ and $u,w\in\cH_\Gamma$. Differentiation and symmetrization give the bilinear identity in Lemma~\ref{lem:pair}. A positive harmonic function removes the lower order term, and quotients of harmonic functions provide coordinates for the unique continuation argument in \cite{CFKU}. Applying Proposition~\ref{prop:principal} to the trace-free part gives a field $W(x,u,du)$. Commuting two variations and using the zero trace on $\Gamma$ eliminate the dependence on $du$. A single change of coordinates of order $s^{k-1}$ then accounts for the quadratic term in $p$ and the symmetric part of the coefficient of $s^{k-1}p$. The remaining term is $s^{k-1}K_*p$ with $K_*^t=-K_*$ (Theorem~\ref{thm:hom}).

	For smooth $J$ we linearize at each small $f$. The skew part of $D_pJ$ contributes a tangential derivative to the flux, which we recover by testing with opposite phases. The remaining flux is a magnetic conormal derivative. By \cite{CFKU} we obtain a diffeomorphism $\Phi_f$ and a positive function $a_f$ relating the two linearized solution maps (Lemma~\ref{lin}). We prove that
	\[
	u_{1,f}(x)=u_{1,\widetilde f}(x) \implies \Phi_f(x)=\Phi_{\widetilde f}(x).
	\]
	Write $v_j^h=\partial_hu_{j,f}$ for the derivative in the direction $h\in C_c^\infty(\Gamma)$. Commuting two variations in $v_1^h=a_f(v_2^h\circ\Phi_f)$ shows that $\partial_h\Phi_f(x)$ depends only on $v_1^h(x)$ and $dv_1^h(x)$. Varying the Hessian with $v_1^h(x)=0$ and $dv_1^h(x)=0$ eliminates the dependence on $dv_1^h(x)$. Along smooth paths in finite-dimensional families of boundary data with $u_{1,f}(x)$ fixed, both $\Phi_f(x)$ and $u_{2,f}(\Phi_f(x))$ are constant.

	We join two such boundary values by correcting the straight segment with a varying multiple of a fixed nonnegative function supported in $\Gamma$. Writing $s=u_{1,f}(x)$ gives $\Phi_f(x)=F(x,s)$ and $u_{2,f}(\Phi_f(x))=T(x,s)$. After this change of variables, the difference of the nonlinearities is affine in $p$ since its derivative in $p$ is skew-symmetric. Where $(x,s,0)$ is attainable, the normalization $J_j(x,s,0)=0$ gives an elliptic equation for $T(\cdot,s)-s$. Zero Cauchy data on $\Gamma$ give $T(\cdot,s)=s$ on each component meeting $\Gamma$. For $J_j$ real analytic in $p$, a uniform bound on $(d\Phi_f)^{-1}\partial_s F$ permits continuation to a fixed ball about $p=0$ over all attainable $(x,s)$.

	\para{Organization of the paper} Section~\ref{sec:tensor} contains the proofs of Theorems~\ref{thm:three} and~\ref{thm:current}. To prove Theorem~\ref{thm:finite}, we characterize the kernel at each order of linearization in Section~\ref{sec:finite}. In Section~\ref{sec:smooth}, we prove Theorem~\ref{attain} and deduce Theorem~\ref{germ} by considering attainable triples with $p=0$. Sharp bounds near the unobserved boundary are obtained in Section~\ref{sec:size}. We conclude in Section~\ref{sec:applications} with three applications.

	\section{Products of harmonic gradients}\label{sec:tensor}

	With $\eta\odot\theta=(\eta\otimes\theta+\theta\otimes\eta)/2$, Theorem~\ref{thm:three} is equivalent to
	\begin{equation}\label{eq:density}
		\overline{\Span\{du\otimes(dv\odot dw):u,v,w\in\cH_\Gamma\}}^{\,L^2}
		=L^2(M;T^*M\otimes\Sym^2T^*M).
	\end{equation}
	Raising all three indices identifies the orthogonal complement of the span on the left with the tensors satisfying \eqref{eq:three}. Symmetry in the last two indices reflects the interchange of the two boundary variations in $D^2\Lambda_{g,J}^\Gamma(0)$.

	We work over $\R$ unless otherwise stated. Write $\ii=\sqrt{-1}$, $\langle\xi,\eta\rangle_g=\eta(\xi^\sharp)$ and $|\xi|_g^2=\langle\xi,\xi\rangle_g$ for $\xi,\eta\in T_x^*M$. For $A:T_x^*M\to T_xM$ let $\sympart A=(A+A^t)/2$ and $\skewpart A=(A-A^t)/2$, with the transpose as in \eqref{eq:skew}. In coordinates, $\partial_i=\partial/\partial x^i$, $(g^{ij})=(g_{ij})^{-1}$ and repeated upper and lower indices are summed from $1$ to $n$. We write tensor densities relative to $dx$. In particular,
	\begin{equation}\label{eq:volume_form}
		dV_g=\mu\,dx,\quad \mu=\sqrt{\det(g_{ij})},\quad \Div_g X=\mu^{-1}\partial_i(\mu X^i).
	\end{equation}
	The conductivity density $\sigma=g^{-1}dV_g$ determines $g$ since $\det\sigma=(\det g)^{(n-2)/2}$.

	Fix $u$ in \eqref{eq:three}. To interpret $\mathsf T(du,\cdot,\cdot)dV_g$ as a variation of $\sigma$, let $g_\tau$ be a smooth family of metrics with $g_0=g$ and $\dot g=\partial_\tau g_\tau|_{\tau=0}$. Define $b(\dot g)dV_g=\partial_\tau(g_\tau^{-1}dV_{g_\tau})|_{\tau=0}$. Differentiating the inverse metric and the volume density gives
	\begin{equation}\label{eq:b}
		b(\dot g)=\tfrac12(\tr_g \dot g)g^{-1}-(\dot g)^{\sharp\sharp},\quad
		b^{-1}(S)=\frac{\tr_g S}{n-2}g-S^{\flat\flat}.
	\end{equation}
	Here $S$ is a symmetric contravariant two-tensor, $\sharp\sharp$ and $\flat\flat$ raise and lower both indices, and $\tr_g$ denotes the metric trace. The inverse follows from $\tr_g b(\dot g)=(n-2)\tr_g\dot g/2$.

	\subsection{Harmonic functions with prescribed derivatives}\label{sec:jets}

	\phantomsection\label{def:harmonic-jets}For $x\in M$ and $m\in\N\cup\{0\}$, write the \emph{$m$-jet} of $u\in C^\infty(M)$ as $j_x^m u=(\partial^I u(x))_{|I|\le m}$, where $I=(I_1,\ldots,I_n)\in(\N\cup\{0\})^n$, $|I|=\sum_i I_i$ and $\partial^I=\partial_1^{I_1}\cdots\partial_n^{I_n}$. Equality of jets is coordinate independent. For $x\in M^\circ$ call the jet \emph{harmonic} if $j_x^{m-2}(\Delta_g u)=0$, with no restriction for $m<2$. Denote the space of harmonic $m$-jets by $\cJ_x^m$.

	For harmonic two-jets at one point, see \cite{LLS}. For $m\ge2$, the theorem in \cite{Fug96} realizes every harmonic $m$-jet locally. We extend the argument of \cite{CFKU} to arbitrary finite order at finitely many points with boundary data supported in $\Gamma$.

	\begin{lemma}\label{lem:jets}
		\leavevmode
		\begin{enumerate}[\rm(i)]
			\item\label{item:jets-interior} For $m\in\N\cup\{0\}$ and any finite $\mathcal X\subset M^\circ$, the map
			\[
			\cH_\Gamma\to\bigoplus_{x\in \mathcal X}\cJ_x^m,\quad u\mapsto (j_x^m u)_{x\in \mathcal X}
			\]
			is surjective.
			\item\label{item:jets-local} Let $x_0\in M^\circ$, $N\in\N$, and $L=\dim\cJ_{x_0}^N$. There are $u_1,\ldots,u_L\in\cH_\Gamma$ and a neighborhood $U\subset M^\circ$ of $x_0$ such that
			\[
			\Span\{j_x^m u_1,\ldots,j_x^m u_L\}=\cJ_x^m
			\]
			for all $x\in U$ and $0\le m\le N$.
			\item\label{item:jets-boundary} For any $x\in\Gamma$, the map
			\[
			\cH_\Gamma\to\R\oplus T_x^*M,\quad u\mapsto (u(x),du(x))
			\]
			is surjective.
		\end{enumerate}
	\end{lemma}

	\begin{proof}
		Choose a nonempty open patch $\Gamma_0\Subset\Gamma$ with $\overline{\Gamma_0}\ne\partial M$. Enlarge $M$ to $\widetilde M$ across $\Gamma_0$, extend $g$ smoothly and let $G$ be the Dirichlet inverse of $P=-\Delta_g$ on $\widetilde M$. Fix a nonempty open set $\mathscr E\Subset\widetilde M^\circ\setminus M$. For $\varphi\in C_c^\infty(\mathscr E)$, the restriction $(G\varphi)|_M$ belongs to $\cH_\Gamma$ since the trace is supported in $\overline{\Gamma_0}$. We prove (i) for these solutions. For use in Section~\ref{sec:size}, we simultaneously prescribe the tangential derivatives of the inward normal derivative through order $k\in\N\cup\{0\}$ at $y_0\in\partial M\setminus\overline{\Gamma_0}$.

		Write $\mathfrak J w$ for the prescribed list of jets. Suppose a linear functional $\mathfrak f$ annihilates $\mathfrak J G\varphi$ for every $\varphi\in C_c^\infty(\mathscr E)$. Extend $\mathfrak f$ to the full jet spaces and put $Z(\varphi)=\mathfrak f(\mathfrak J G\varphi)$ for $\varphi\in C^\infty(\widetilde M)$. Elliptic regularity gives $|Z(\varphi)|\le C\|\varphi\|_{C^a}$ for some $a\in\N$, $a\ge\max\{m,k+1\}$. For $\psi\in C_c^\infty(\widetilde M^\circ\setminus\mathcal X)$, we have $GP\psi=\psi$ and $\mathfrak J\psi=0$, so the distributional transpose satisfies $P^t Z=0$ in $\widetilde M^\circ\setminus\mathcal X$. By assumption $Z=0$ in $\mathscr E$. Removing finitely many points leaves the interior connected, so unique continuation gives $Z=0$ in $\widetilde M^\circ\setminus\mathcal X$.

		Given arbitrary compatible data, choose a smooth $w$ with these data, zero trace and $j^a(Pw)=0$ on $\mathcal X\cup\partial\widetilde M$. To construct $w$ near the boundary, choose a smooth inward normal derivative with the prescribed tangential derivatives at $y_0$. In inward distance coordinates the equations $\partial_t^j Pw|_{t=0}=0$ determine $\partial_t^{j+2}w|_{t=0}$ successively for $0\le j\le a$. At an interior point the derivatives with at most one index in the last coordinate are free at each order. The differentiated equation determines the others in increasing order of the number of derivatives in the last coordinate since the coefficient of $\partial_n^2$ is nonzero. Compatibility preserves the prescribed derivatives. Taylor polynomials and disjoint cutoffs give $w$.

		Cut off $Pw$ in a $\delta$-neighborhood of $\mathcal X\cup\partial\widetilde M$. Derivatives of order $i$ of the cutoff are $O(\delta^{-i})$ and derivatives of order $j\le a$ of $Pw$ are $O(\delta^{a+1-j})$ in this neighborhood. The resulting test functions in $C_c^\infty(\widetilde M^\circ\setminus\mathcal X)$ converge to $Pw$ in $C^a$. Since $GPw=w$, we get $\mathfrak f(\mathfrak J w)=Z(Pw)=0$. This proves (i) and the simultaneous boundary prescription. The argument applies to any finite $\mathcal X\subset\widetilde M^\circ\setminus\overline{\mathscr E}$. For (iii) enlarge $M$ across a patch $\Gamma_0$ containing $x$ and take $\mathcal X=\{x\}$ and $m=1$.

		For (ii) the free derivatives above give surjective projections onto lower harmonic jets and constant dimension $\binom{n+m}{m}-\binom{n+m-2}{m-2}$ for $m\ge2$. Choose a basis of harmonic $N$-jets at $x_0$ by (i). A nonzero maximal minor stays nonzero nearby, and projection gives the assertion for every $m\le N$.
	\end{proof}

	The proof also applies to solutions of $Pu=0$ with trace in $C_c^\infty(\Gamma)$ for a smooth real scalar second-order elliptic operator $P$ with invertible Dirichlet problem on $\widetilde M$. For $m\ge2$ the compatibility condition is $j_x^{m-2}(Pu)=0$.

	Extend the pairings by $\C$-bilinearity. A nonzero $\zeta\in T_x^*M\otimes_\R\C$ is \emph{null} if $\langle\zeta,\zeta\rangle_g=0$. For such $\zeta$, the polynomial $(\zeta\cdot(y-x))^m$ has a harmonic $m$-jet at $x$ for $m\ge2$. All lower derivatives vanish there and the top derivative $m!\,\zeta^{\otimes m}$ has zero trace. We apply Lemma~\ref{lem:jets} to the real and imaginary parts separately.

	\subsection{A compatibility condition for the Lie derivative}\label{sec:lie}

	For the local flow $\Psi_t$ of a smooth vector field $Z$, the \emph{Lie derivative} of a tensor or tensor density $S$ is $\cL_Z S=\partial_t(\Psi_t^*S)|_{t=0}$. We call $Z$ \emph{Killing} if $\cL_Zg=0$.

	For the Levi-Civita connection $\nabla$ of $g$ with Christoffel symbols $\Gamma_{ij}^k$, write $\nabla_i=\nabla_{\partial_i}$, $\nabla_i\partial_j=\Gamma_{ij}^k\partial_k$, $\nabla^i=g^{ij}\nabla_j$ and $\nabla^2u=\nabla du$.

	The trace-free part of a symmetric covariant two-tensor $h$ is $h^0:=h-\frac{1}{n}(\tr_g h)g$. For $Z=X^\flat$, $Z_j=g_{jk}X^k$, write
	\begin{equation}\label{eq:Lie_divergence_free}
		(\cL_Xg)_{ij}=\partial_i Z_j+\partial_j Z_i-2\Gamma_{ij}^k Z_k,\quad
		\mathcal D X:=(\cL_Xg)^0=\cL_Xg-\frac{2}{n}(\Div_g X)g.
	\end{equation}

	For fixed $u\in\cH_\Gamma$, \eqref{eq:three} and \cite{CFKU} give
	\[
	\cL_{X_u}g=\mathcal B(du),\quad
	\mathcal B(\xi):=b^{-1}(\mathsf T(\xi,\cdot,\cdot))
	\]
	for some $X_u\in H^1(M;TM)$ vanishing on $\Gamma$. The product rule
	\[
	\cL_{uY}g=du\otimes Y^\flat+Y^\flat\otimes du+u\cL_Yg
	\]
	suggests looking for a single vector field $Y$ such that $\cL_{X_u}g=\cL_{uY}g$ for all $u\in\cH_\Gamma$. In Proposition~\ref{prop:principal} we prove the existence of such a field for the more general equation $\cL_{X_u}g=\mathcal B(du)+uB_0$ and its trace-free analogue. We first examine the symbols in finitely many null directions. All sums in the next lemma and its proof are written explicitly.

	\begin{lemma}\label{lem:null}
		Fix $x\in M$ and set $\mathcal E_\xi\eta=\xi\otimes\eta+\eta\otimes\xi$ in the full case and $\mathcal E_\xi\eta=(\xi\otimes\eta+\eta\otimes\xi)^0$ in the trace-free case. Let $\mathcal B:T_x^*M\to\Sym^2 T_x^*M$ be real linear. Extend $\mathcal E_\xi\eta$ by complex bilinearity and $\mathcal B$ by complex linearity. Suppose
		\begin{equation}\label{eq:range}
			\mathcal B(\zeta)\in\operatorname{ran}\mathcal E_\zeta
			\quad\text{for all }\zeta=e^i+\ii e^j,\quad i\ne j,
		\end{equation}
		in some orthonormal coframe $\{e^1,\ldots,e^n\}$ at $x$. Then a unique $a\in T_x^*M$ satisfies $\mathcal B(\xi)=\mathcal E_\xi a$ for all $\xi\in T_x^*M$.
	\end{lemma}

	\begin{proof}
		Write $e_i=(e^i)^\sharp$ and $B_{i,jk}=\mathcal B(e^i)(e_j,e_k)$. For $\zeta=e^i+\ii e^j$ with $i\ne j$, \eqref{eq:range} gives $\mathcal B(\zeta)(\zeta^\sharp,\cdot)\in\C\zeta$ since $\zeta$ is null. Taking real and imaginary parts after evaluation on $e_k$ for $k\notin\{i,j\}$ and on $\zeta^\sharp$ gives
		\[
			B_{i,ik}=B_{j,jk},\quad B_{i,jk}=-B_{j,ik},\quad B_{i,ii}-B_{i,jj}=2B_{j,ji}.
		\]
		The first identity defines $a_k=B_{i,ik}$ independently of $i\ne k$. For three distinct indices, symmetry in the last pair and the second identity give $B_{i,jk}=-B_{j,ki}=B_{k,ij}=-B_{i,jk}$. The last identity now gives $\mathcal B(e^i)=e^i\otimes a+a\otimes e^i+q_i g$ with $a=\sum_k a_ke^k$ and $q_i=B_{i,ii}-2a_i$.

		In the full case $\mathcal B(\zeta)(e_k,e_k)=0$ for $k\notin\{i,j\}$ gives $q_i+\ii q_j=0$. In the trace-free case $\operatorname{Re}\tr_g\mathcal B(\zeta)=0$ gives $nq_i=-2a_i$. In both cases $\mathcal B(e^i)=\mathcal E_{e^i}a$ and the off-diagonal entries determine $a$ uniquely.
	\end{proof}

\begin{proposition}\label{prop:principal}
	Let $\mathcal E X=\cL_Xg$ or $\mathcal E X=\mathcal D X$ as in \eqref{eq:Lie_divergence_free}. Replacing $\partial_j$ by $\xi_j$ gives the principal symbol $X\mapsto\mathcal E_\xi X^\flat$ with $\mathcal E_\xi$ as in Lemma~\ref{lem:null}. Let $\mathcal B:T^*M\to\Sym^2 T^*M$ be fiberwise linear with $L^2$ coefficients and let $B_0\in L^2(M;\Sym^2 T^*M)$. For $\mathcal E=\mathcal D$, assume $\mathcal B$ and $B_0$ take values in the trace-free tensors. Suppose every $u\in\cH_\Gamma$ admits a vector field $X_u\in H^1_{\rm loc}(M^\circ;TM)$ satisfying
	\begin{equation}\label{eq:LXP}
		\mathcal E X_u=\mathcal B(du)+uB_0\quad\text{in }M^\circ.
	\end{equation}
	Then there exists a unique $Y\in H^1(M;TM)$ such that, for almost every $x\in M$ and all $\xi\in T_x^*M$,
	\begin{equation}\label{eq:principalY}
		\mathcal B(\xi)=\mathcal E_\xi Y^\flat,\quad B_0=\mathcal E Y.
	\end{equation}
	If for each $u\in\cH_\Gamma$ the field $X_u$ can be chosen locally in $H^1$ up to a fixed open patch $\Sigma\subset\Gamma$ with zero trace on $\Sigma$, then $Y|_\Sigma=0$.
\end{proposition}

\begin{proof}
	We derive the range condition \eqref{eq:range} from \eqref{eq:LXP}. Once $\mathcal B$ determines $Y$, subtracting $uY$ from $X_u$ leaves $u(B_0-\mathcal E Y)$ on the right.

	\medskip

	{\it Step 1. The highest derivatives.} In local coordinates let $D^sX=(\partial^I X)_{|I|=s}$ and $D^{\le s}X=(\partial^I X)_{|I|\le s}$ for a vector field or tensor with distributional components. We count each multi-index once and regard $D^sX$ as symmetric in the derivative indices. For $\mathcal F=\mathcal E X$ and $s\in\N$, write
	\[
	D^{s-1}\mathcal F=\mathsf A_sD^sX+\mathsf C_sD^{\le s-1}X
	\]
	with smooth matrices $\mathsf A_s$ and $\mathsf C_s$. In the full case, the terms of order $s$ in $\partial^I(\cL_Xg)_{jk}$ are
	\[
	(\mathsf A_sD^sX)_{I,jk}=g_{k\ell}\partial^I\partial_jX^\ell+g_{j\ell}\partial^I\partial_kX^\ell,\quad |I|=s-1.
	\]
	In the trace-free case, subtract $\frac{2}{n}g_{jk}\partial^I\partial_\ell X^\ell$ from the right hand side. All other terms form $\mathsf C_sD^{\le s-1}X$. We will use $\mathsf A_3$ to recover $D^3X$ and $\mathsf A_4$ to eliminate $D^4X$.

	Fix $x_0$ and write $y=x-x_0$. Let $\mathcal E^{(0)}$ be the first-order part of $\mathcal E$ with coefficients frozen at $x_0$. Then $\mathcal E^{(0)}Z=eZ$ in the full case and $\mathcal E^{(0)}Z=(eZ)^0$ in the trace-free case, where
	\[
	(eZ)_{jk}=\partial_j Z_k+\partial_k Z_j,\quad Z_k=g_{k\ell}(x_0)Z^\ell,
	\]
	and the trace is taken with respect to $g(x_0)$. Given an array $P=(P_I)_{|I|=s}$ with $P_I\in T_{x_0}M$, the homogeneous vector polynomial $Z(y)=\sum_{|I|=s}P_I y^I/I!$ satisfies
	\begin{equation}\label{eq:polynomial}
		D^sZ(0)=P,\quad \mathsf A_s(x_0)P=D^{s-1}(\mathcal E^{(0)}Z)(0),
	\end{equation}
	where $y^I=\prod_i(y^i)^{I_i}$ and $I!=\prod_i I_i!$.

	We claim that $\mathsf A_s(x_0)$ is injective for $s\ge3$. If $\mathsf A_s(x_0)P=0$, then $\mathcal E^{(0)}Z=0$ by \eqref{eq:polynomial} and homogeneity of degree $s-1$. In coordinates orthonormal at $x_0$, direct differentiation gives
	\begin{equation}\label{eq:secondZ}
		2\partial_{ij}Z_k=\partial_i(eZ)_{jk}+\partial_j(eZ)_{ik}-\partial_k(eZ)_{ij}.
	\end{equation}
	Let $\theta=\frac1n\Div Z$. In the full case $eZ=0$ and $\theta=0$. In the trace-free case $(eZ)^0=0$, so $eZ=2\theta\Id$ in either case. Substitution into \eqref{eq:secondZ} gives
	\[
	\partial_{ij}Z_k=\delta_{jk}\partial_i\theta+\delta_{ik}\partial_j\theta-\delta_{ij}\partial_k\theta.
	\]
	Differentiating in $y^k$ and summing over $k$ give
	\[
	n\partial_{ij}\theta=\partial_{ij}(\Div Z)=2\partial_{ij}\theta-\delta_{ij}\Delta\theta.
	\]
	Taking the trace in $i,j$ gives $2(n-1)\Delta\theta=0$. Since $n\ge3$, we have $D^2\theta=0$ and then $D^3Z=0$. Homogeneity gives $Z=0$, proving the claim.

	Let $\Pi$ be the orthogonal projection onto $(\operatorname{ran}\mathsf A_4)^\perp$ in the Euclidean inner product on the components of $D^3\mathcal F$. Extend all maps by $\C$-linearity. For $0\ne\zeta\in T_{x_0}^*M\otimes_\R\C$, put $M_\zeta S=\Pi(\zeta^{\otimes3}\otimes S)$, where $S$ is a complex symmetric two-tensor, trace-free when $\mathcal E=\mathcal D$. We claim that
	\begin{equation}\label{eq:toprange}
		\ker M_\zeta=\operatorname{ran}\mathcal E_\zeta.
	\end{equation}
	Since $\ker\Pi=\operatorname{ran}\mathsf A_4$, $M_\zeta S=0$ precisely when $\mathsf A_4(x_0)P=\zeta^{\otimes3}\otimes S$ for some array $P$ over $\C$. For the quartic $Z$ in \eqref{eq:polynomial} with $s=4$, this reads
	\[
	D^3(\mathcal E^{(0)}Z)(0)=\zeta^{\otimes3}\otimes S
	=D^3\left(\frac{(\zeta\cdot y)^3}{3!}S\right)(0).
	\]
	Since both polynomials are homogeneous of degree three, Taylor's formula gives $\mathcal E^{(0)}Z(y)=(\zeta\cdot y)^3S/3!$, and the converse follows by taking three derivatives.

	Regard $Z$ as a polynomial on the complexified tangent space. For $w\in\ker\zeta$, the constant coefficients give $\mathcal E^{(0)}(\partial_w Z)=\partial_w(\mathcal E^{(0)}Z)=0$. Since $\partial_w Z$ is homogeneous of degree three, injectivity of $\mathsf A_3(x_0)$ gives $\partial_w Z=0$. Choose a complex vector $v$ with $\zeta(v)=1$. Since $Z$ is constant on lines parallel to $\ker\zeta$ and $y-(\zeta\cdot y)v\in\ker\zeta$, we have $Z(y)=(\zeta\cdot y)^4Z(v)$. With $a^\sharp=4!Z(v)$ we obtain
	\[
	Z(y)=\frac{(\zeta\cdot y)^4}{4!}a^\sharp,\quad
	\mathcal E^{(0)}Z(y)=\frac{(\zeta\cdot y)^3}{3!}\mathcal E_\zeta a.
	\]
	Comparing coefficients gives $S=\mathcal E_\zeta a$. Conversely, the same quartic realizes every tensor of this form.

	Since $\mathsf A_3$ and $\mathsf A_4$ have full column rank, $\Pi$ is smooth and $\mathsf A_3$ admits a smooth left inverse $\mathsf L_3$. In particular,
	\begin{equation}\label{eq:D3X}
		D^3X=\mathsf L_3(D^2\mathcal F-\mathsf C_3D^{\le2}X).
	\end{equation}
	Put $W=D^{\le2}X$. By \eqref{eq:D3X}, for each $i=1,\ldots,n$ there exist smooth matrices $A_i,B_i$ such that
	\[
	\partial_iW=A_iW+B_iD^2\mathcal F.
	\]
	Since $\Pi\mathsf A_4=0$, substituting \eqref{eq:D3X} into $\Pi D^3\mathcal F=\Pi\mathsf C_4D^{\le3}X$ gives $\Pi D^3\mathcal F=AW+BD^2\mathcal F$ for some smooth matrices $A,B$. At each differentiation we replace $\partial_iW$ by the above expression. After $k$ differentiations the highest derivative of $\mathcal F$ on the right has order at most $k+2$, while the derivatives of $X$ still have order at most two.
	
	The array $W$ has $d=n(1+n+n(n+1)/2)$ components. Taking $k=d$ and writing $r=d+3$, we obtain
	\begin{equation}\label{eq:prolong}
		D^d(\Pi D^3\mathcal F)=RW+\sum_{j=0}^{r-1}R_jD^j\mathcal F
	\end{equation}
	with smooth matrices depending only on $\mathcal E$ and the choice of local coordinates. In particular, $\dim\operatorname{ran}R(x)\le d$ independently of the null direction. The choice of $d$ will allow us to separate $d+1$ distinct directions in Step~2.

	\medskip

	{\it Step 2. Elimination of the vector fields.} In a smooth orthonormal coframe on an interior chart choose a countable dense set of null covectors of Hermitian norm one, including the normalized directions in \eqref{eq:range}. By Lemma~\ref{lem:jets}\ref{item:jets-local}, on a smaller chart a fixed family $u_1,\ldots,u_L\in\cH_\Gamma$ spans the harmonic jets of orders $r$ and $r+1$. For $m\in\{r,r+1\}$ and each such $\zeta$, choose smooth coefficients $c_\ell$ with values in $\C$ such that
	\[
		\sum_{\ell=1}^L c_\ell D^j u_\ell=0\quad(0\le j<m),\quad
		\sum_{\ell=1}^L c_\ell D^m u_\ell=\zeta^{\otimes m}.
	\]
	This is the harmonic jet of $y\mapsto(\zeta(x)\cdot(y-x))^m/m!$ at $x$. For each order a fixed maximal minor stays invertible on a smaller chart, giving smooth $c_\ell$.

	Put $X_\ell=X_{u_\ell}$ and $U_\zeta=\sum_\ell c_\ell D^{\le2}X_\ell$. Although $D^2X_\ell$ may be distributional, $U_\zeta\in L^2_{\rm loc}$. Indeed, \eqref{eq:LXP} and the conditions for $j=0,1$ give $\sum_\ell c_\ell\mathcal E X_\ell=0$. For $V=\sum_\ell c_\ell X_\ell$ the product rule gives
	\[
		\mathcal E V=\sum_\ell\mathcal E_{dc_\ell}X_\ell^\flat\in H^1_{\rm loc}.
	\]
	For $\xi\ne0$ the symbol is injective, since $\xi\otimes a+a\otimes\xi$ has rank at most two and can be a multiple of $g$ only if it vanishes. Interior elliptic regularity for $\mathcal E^t\mathcal E$, with $\mathcal E^t$ the formal transpose, gives $V\in H^2_{\rm loc}$. Every term in $D^{\le2}V-U_\zeta$ has at most one derivative on $X_\ell$ since at least one falls on $c_\ell$. This proves $U_\zeta\in L^2_{\rm loc}$.

	Take $m=r+1$. Apply \eqref{eq:prolong} to each $X_\ell$ with $\mathcal F_\ell=\mathcal B(du_\ell)+u_\ell B_0$ before multiplying by $c_\ell$ and summing. No derivative falls on $c_\ell$. Every term involving $B_0$, $R_j$, or a derivative of $\Pi$ or $\mathcal B$ contains $\sum_\ell c_\ell\partial^Iu_\ell$ with $|I|<m$. This smooth factor vanishes identically, even when multiplied by a distribution. Only the term with all $r$ derivatives on $du_\ell$ remains, giving
	\begin{equation}\label{eq:fixedorder}
		\zeta^{\otimes d}\otimes M_\zeta\mathcal B(\zeta)=R U_\zeta.
	\end{equation}

	By countability, \eqref{eq:fixedorder} holds for all chosen directions at a.e. $x$. Fix such an $x$. If $M_\zeta\mathcal B(\zeta)\ne0$ for some null $\zeta$, continuity gives $d+1$ pairwise nonproportional directions $\zeta_1,\ldots,\zeta_{d+1}$ in the dense set with nonzero values. Indeed, for $n\ge3$ the imaginary part can be rotated in the orthogonal complement of the real part. For fixed $i$ and each $j\ne i$, choose $v_j$ with $\zeta_j(v_j)=0$ and $\zeta_i(v_j)=1$. Contracting the first $d$ indices in a linear relation among the left sides of \eqref{eq:fixedorder} against these $d$ vectors isolates the $i$th term. The $d+1$ tensors are linearly independent in $\operatorname{ran}R(x)$, contradicting $\dim\operatorname{ran}R(x)\le d$. We conclude that $M_\zeta\mathcal B(\zeta)=0$ for every null $\zeta$.

	\medskip

	{\it Step 3. Determination of $\mathcal B$ and $B_0$.} By \eqref{eq:toprange} and Lemma~\ref{lem:null}, $\mathcal B(\xi)=\mathcal E_\xi Y^\flat$ for a unique vector field $Y$. With $e_i=(e^i)^\sharp$, contraction gives $\sum_{i=1}^n\mathcal B(e^i)(e_i,e_j)=c_nY^\flat(e_j)$, where $c_n=n+1$ in the full case and $c_n=n+1-2/n$ in the trace-free case. In particular $|Y|\le C_n|\mathcal B|$. Uniqueness on overlaps and a countable cover give $Y\in L^2(M;TM)$.

	Now choose the coefficients $c_\ell$ and the corresponding $U_\zeta$ with $m=r$. Put $\Theta=B_0-\mathcal E Y$. By the product rule, $\mathcal E(X_\ell-u_\ell Y)=u_\ell\Theta$ in distributions. Since $r>2$, every term in $\sum_\ell c_\ell D^{\le2}(u_\ell Y)$ vanishes by the jet conditions. Applying \eqref{eq:prolong} to $X_\ell-u_\ell Y$ and summing gives
	\[
		\zeta^{\otimes d}\otimes M_\zeta\Theta=R U_\zeta.
	\]
	Only the term with all $r$ derivatives on $u_\ell$ survives on the left. Contracting the first $d$ indices with a smooth $v$ satisfying $\zeta(v)=1$ gives $M_\zeta\Theta\in L^2_{\rm loc}$ for each chosen direction.

	For the normalized directions in \eqref{eq:range}, the map $S\mapsto(M_\zeta S)_\zeta$ has a smooth real left inverse on the target bundle of $\mathcal E$. Indeed, by \eqref{eq:toprange} a real tensor in the kernel satisfies $S(\zeta^\sharp,\zeta^\sharp)=0$ in all these directions. The diagonal entries of $S$ agree and the off-diagonal entries vanish. The multiple of $g$ vanishes by the trace condition or, in the full case, by evaluation on $e_k,e_k$ with $k\notin\{i,j\}$. Applying the left inverse to the real and imaginary parts gives $\Theta\in L^2_{\rm loc}$. The pointwise argument following \eqref{eq:fixedorder} now gives $M_\zeta\Theta=0$ in every null direction, so $\Theta=0$.
	
	\medskip

	{\it Step 4. Regularity up to the boundary.} Let $\Omega$ be a coordinate ball or boundary half-ball with closure in an interior or boundary chart, respectively. By \eqref{eq:D3X} with $X=Y$ and $\mathcal F=B_0$,
	\[
	D^3Y=\mathsf L_3(D^2B_0-\mathsf C_3D^{\le2}Y)\in H^{-2}(\Omega)=(H^2_0(\Omega))^*,
	\]
	since $Y,B_0\in L^2$ and the coefficients are smooth up to the boundary. Applying \cite[Corollary~9]{LN22} with $(m,k,p)=(1,3,2)$ on a finite cover gives $Y\in H^1(M;TM)$.

	For the trace assertion, choose disjoint nonempty open patches $\Sigma_1,\Sigma_2\Subset\Sigma$. For $f\in C_c^\infty(\Sigma_1)$, let $u\in\cH_\Gamma$ have boundary value $f$ and choose $X_u$ with zero trace on $\Sigma$. By \eqref{eq:LXP} and \eqref{eq:principalY}, $Z:=X_u-uY$ satisfies $\mathcal E Z=0$ in $M^\circ$ and $Z|_{\Sigma_2}=0$. Extend $g$ smoothly and $Z$ by zero across $\Sigma_2$. The zero trace on $\Sigma_2$ ensures that $\mathcal E Z=0$ across the patch. By elliptic regularity for $\mathcal E^t\mathcal E$, $Z$ is smooth. With $\mathcal F=0$, \eqref{eq:D3X} shows that the two-jet of $Z$ satisfies a homogeneous linear system of ordinary differential equations along smooth curves. The initial two-jet vanishes for any curve starting in the added open set, so $Z=0$ throughout $M^\circ$ by uniqueness. Taking traces on $\Sigma$, we obtain $fY|_\Sigma=X_u|_\Sigma=0$ for every $f\in C_c^\infty(\Sigma_1)$. Since $\Sigma_1$ can be chosen around any point of $\Sigma$, $Y|_\Sigma=0$.
\end{proof}

	\subsection{Proofs of the density and recovery results}\label{sec:products}\label{sec:recovery}

	\begin{proof}[Proof of Theorem~\ref{thm:three}]
		Fix $u\in\cH_\Gamma$. By \eqref{eq:three} and \cite[Theorem~1.3]{CFKU}, there exists $X_u\in H^1(M;TM)$ vanishing on $\Gamma$ such that $\cL_{X_u}g=b^{-1}(\mathsf T(du,\cdot,\cdot))$. Applying Proposition~\ref{prop:principal} with $B_0=0$, we obtain a Killing field $Y$ vanishing on $\Gamma$. By uniqueness along curves as in Step~4, $Y=0$, so $\mathsf T=0$ by \eqref{eq:principalY}.
	\end{proof}

	\begin{remark}\label{rem:secondproof}
		Only the first identity in \eqref{eq:principalY} is needed for Theorem~\ref{thm:three}. Applying $b$ and interchanging $u,v$ give
		\[
		\mathsf T(du,dv,dw)+\mathsf T(dv,du,dw)=-2dw(Y)\langle du,dv\rangle_g.
		\]
		Fix $w\in\cH_\Gamma$. Integrating and using \eqref{eq:three} and \cite[Corollary~1.4]{CFKU} yields $dw(Y)=0$ a.e. Choosing local bases of harmonic differentials on a countable cover of $M^\circ$ by Lemma~\ref{lem:jets} gives $Y=0$ a.e.
	\end{remark}

	\begin{corollary}\label{cor:higher}
		Fix $k\in\N$, $k\ge3$. Let $\mathsf T\in L^2(M;(TM)^{\otimes k})$ be symmetric in at least one fixed pair of indices. If
		\begin{equation}\label{eq:higher}
			\int_M \mathsf T(du_1,\ldots,du_k)\dd=0\quad\text{for all }u_1,\ldots,u_k\in\cH_\Gamma,
		\end{equation}
		then $\mathsf T=0$ a.e.
	\end{corollary}

	\begin{proof}
		After reordering, assume symmetry in the second and third slots. For fixed $u_4,\ldots,u_k$, contraction with $du_4,\ldots,du_k$ gives an $L^2$ three-tensor vanishing a.e. by Theorem~\ref{thm:three}. Choose the differentials from local bases on a countable cover of $M^\circ$ by Lemma~\ref{lem:jets}. All components vanish outside a common null set.
	\end{proof}

	\para{Higher order linearization} For \eqref{pde}, the $C^{1,\alpha}$ product estimate gives smoothness of $u\mapsto (\Div_g J(x,u,du),u|_{\partial M})$. By \eqref{normal}, the derivative at zero is the Dirichlet operator for $\Delta_g$, an isomorphism from $C^{2,\alpha}(M)$ onto $C^{0,\alpha}(M)\times C^{2,\alpha}(\partial M)$. The implicit function theorem gives a unique small solution depending smoothly on $f$ with $\|u_f\|_{C^{2,\alpha}}\le C\|f\|_{C^{2,\alpha}}$. The derivative remains invertible in a smaller ball. For a smooth finite-dimensional family of smooth data, elliptic regularity and the implicit function theorem in higher H\"older spaces at each parameter give joint smoothness in the parameters and $x$. Smallness is required only in $C^{2,\alpha}(\partial M)$.

	For $h_1,\ldots,h_k\in C_c^\infty(\Gamma)$ the linearizations in \eqref{eq:DN} are given by
	\[
	D^k\Lambda_{g,J}^\Gamma(f)[h_1,\ldots,h_k]
	=\partial_{\tau_1}\cdots\partial_{\tau_k}\Lambda_{g,J}^\Gamma\Big(f+\sum_{j=1}^k\tau_j h_j\Big)\Big|_{\tau=0}.
	\]
	For any smooth map $f\mapsto U_f$ we use $\partial_h U_f=\partial_\tau U_{f+\tau h}|_{\tau=0}$.

	Let $u,w\in\cH_\Gamma$ have traces $f,h$, respectively. For the first linearization at zero Dirichlet data, put $v=\partial_\tau u_{\tau f}|_{\tau=0}$. Since $u_0=0$ and $\partial_sJ(x,0,0)=0$, by \eqref{normal} we have
	\[
	\partial_\tau J(x,u_{\tau f},du_{\tau f})|_{\tau=0}=\partial_sJ(x,0,0)v+D_pJ(x,0,0)[dv]=\nabla_g v.
	\]
	Differentiating \eqref{pde} at $\tau=0$ gives $\Delta_g v=0$ in $M^\circ$ and $v|_{\partial M}=f$, so $v=u$. Applying the divergence theorem to $wJ(x,u_{\tau f},du_{\tau f})$ and using \eqref{pde} and \eqref{eq:DN}, we obtain
	\begin{equation}\label{eq:weak}
		\langle\Lambda_{g,J}^\Gamma(\tau f),h\rangle=\int_M dw(J(x,u_{\tau f},du_{\tau f}))\dd.
	\end{equation}
	Differentiating \eqref{eq:weak} at $\tau=0$ and integrating by parts using $\Delta_g u=0$ and $\supp h\subset\Gamma$ give
	\begin{equation}\label{eq:linear}
		\langle D\Lambda_{g,J}^\Gamma(0)f,h\rangle=\int_M\langle du,dw\rangle_g\dd=\int_\Gamma h\,\partial_\nu u\,dS_g.
	\end{equation}
	The complexified $D\Lambda_{g,J}^\Gamma(0)$ has the local Cauchy data set of $\Delta_g$ as its graph. By \eqref{eq:data} with $k=1$ and \cite[Corollary~1.2(i)]{CFKU}, $\iota$ extends to an isometry $\Phi$. After changing variables in \eqref{eq:weak}, set $(M,g)=(M_1,g_1)$ and write $J_2$ for $\Phi^*J_2$.

	\begin{lemma}\label{lem:comparison}
		Fix $k\in\N$, $k\ge2$. Suppose $t_{k-1}J_1=t_{k-1}J_2$ and set $H:=t_k(J_1-J_2)$. For $u,w\in\cH_\Gamma$ with traces $f,h$, respectively,
		\begin{equation}\label{eq:comparison}
			\frac{1}{k!}\langle D^k(\Lambda_{J_1}^\Gamma-\Lambda_{J_2}^\Gamma)(0)[f,\ldots,f],h\rangle
			=\int_M dw(H(x,u,du))\dd.
		\end{equation}
	\end{lemma}

	\begin{proof}
		Write $v_j=u_{j,\tau f}=\tau u+O(\tau^2)$ in $C^{2,\alpha}$ by smooth dependence. Since $t_{k-1}(J_1-J_2)=0$, $H$ is homogeneous of degree $k$ and $\Div_g J_1(x,v_2,dv_2)=O(\tau^k)$ in $C^\alpha$. The traces agree, so the smooth local inverse for $J_1$ yields $v_1-v_2=O(\tau^k)$ in $C^{2,\alpha}$. Expanding $J_1$ at $(v_2,dv_2)$ and using \eqref{normal} gives in $C^{1,\alpha}(M;TM)$
		\[
		J_1(x,v_1,dv_1)-J_2(x,v_2,dv_2)
		=\nabla_g(v_1-v_2)+\tau^kH(x,u,du)+O(\tau^{k+1}).
		\]
		The first term integrates to zero against $dw$ since $w$ is harmonic and $v_1-v_2$ has zero trace. Comparing coefficients in \eqref{eq:weak} gives \eqref{eq:comparison}.
	\end{proof}

	\begin{proof}[Proof of Theorem~\ref{thm:current} and Corollary~\ref{cor:analytic}]
		For $J_j=J_j(x,p)$, assume $D_p^\ell J_1(x,0)=D_p^\ell J_2(x,0)$ for $1\le\ell<k$. The induction starts at $k=2$ by \eqref{normal}. By \eqref{eq:data} and polarization of \eqref{eq:comparison},
		\[
		\int_M dw(D_p^k(J_1-J_2)(x,0)[du_1,\ldots,du_k])\dd=0,\quad u_1,\ldots,u_k,w\in\cH_\Gamma.
		\]
		Corollary~\ref{cor:higher} and smoothness give equality of the $k$th derivatives on $M$. Two isometries extending $\iota$ agree on inward unit normals along $\Gamma_1$ and hence on a collar of $\Gamma_1$ by the normal geodesics. Connectedness gives uniqueness on $M_1$. If the DN maps agree near $f=0$, all Taylor coefficients agree. Real analyticity in $p$ extends the equality to the common ball.
	\end{proof}

	\section{Determination from finitely many linearizations}\label{sec:finite}

	After identifying the metrics, fix $k\in\N$, $k\ge2$, with $t_{k-1}J_1=t_{k-1}J_2$. By Lemma~\ref{lem:comparison} and polarization, the $k$th linearizations at zero agree if and only if $H=t_k(J_1-J_2)$ satisfies $\int_M dw(H(x,u,du))\dd=0$ for all $u,w\in\cH_\Gamma$. Differentiation along $u+\tau v$ and symmetrization in $v,w$ give a bilinear identity involving $\sympart D_pH$ and $d(vw)$.

	\subsection{A bilinear identity with a lower order term}\label{sec:bilin}

	\begin{lemma}\label{lem:pair}
		Let $S\in L^2(M;\Sym^2 TM)$ and $B\in L^2(M;TM)$. Suppose
		\begin{equation}\label{eq:pair}
			\int_M(S(dv,dw)+\tfrac12 d(vw)(B))\dd=0,\quad v,w\in\cH_\Gamma.
		\end{equation}
		Let $\Sigma$ be a boundary coordinate ball compactly contained in a larger coordinate ball in $\Gamma$. There exist $X\in H^1_{\rm loc}(M^\circ\cup\Sigma;TM)$ and $\vartheta\in H^1_{\rm loc}(M^\circ\cup\Sigma)$, both with zero trace on $\Sigma$, such that
		\begin{equation}\label{eq:pairgauge}
			S=-b(\cL_Xg)+2\vartheta g^{-1},\quad \Div_g(B-2\nabla_g \vartheta)=0.
		\end{equation}
		Both identities hold in distributions across $\Sigma$ after extending $S,B,X,\vartheta$ by zero and $g$ smoothly. In particular, if $S=\varpi g^{-1}$, the zero extension of $\varpi$ belongs to $H^1_{\rm loc}$ across $\Sigma$ and
		\begin{equation}\label{eq:scalarpair}
			\Div_g(B-\nabla_g \varpi)=0\quad\text{in }M^\circ\text{ and across }\Sigma.
		\end{equation}
	\end{lemma}

	\begin{proof}
		After zero extension, the second term in \eqref{eq:pair} pairs $-\tfrac12\Div_g B$ with $vw$. A positive harmonic function removes this term locally. Quotients of harmonic functions give the coordinates required in \cite{CFKU}.

		As in Lemma~\ref{lem:jets}, enlarge $M$ to $\widetilde M$ over a patch $\Sigma'\Subset\Gamma$ containing $\overline\Sigma$, with $\mathscr E=\widetilde M^\circ\setminus M$ connected. Extend $g$ smoothly and $S,B$ by zero. Let $G:H^{-1}(\widetilde M)\to H^1_0(\widetilde M)$ be the Dirichlet inverse of $P=-\Delta_g$, where $H^{-1}=(H^1_0)^*$, and let $G(x,y)$ be the kernel relative to $dV_g(y)$. For $v\in C^\infty(\widetilde M)$ and $w\in H^1_0(\widetilde M)$ define $\langle Lv,w\rangle$ by the integral in \eqref{eq:pair}. Then $\|Lv\|_{H^{-1}}\le C(\|S\|_{L^2}+\|B\|_{L^2})\|v\|_{C^1}$.

		On a connected open set $\mathscr E\subseteq V\subseteq\widetilde M^\circ$ let $\mathscr Q v=dv(X)+\vartheta v$ with $H^1_{\rm loc}$ coefficients vanishing on $\mathscr E$. Set $L'=L-P\mathscr Q-\mathscr Q^tP$, with transpose relative to $dV_g$. Integrating the divergence of $\langle dv,dw\rangle_g X$ gives, for $v,w\in C_c^\infty(V)$,
		\begin{equation}\label{eq:pairres}
			\langle L'v,w\rangle=\int_V(S'(dv,dw)+\tfrac12 d(vw)(B-2\nabla_g \vartheta))\dd,
		\end{equation}
		where $S'=S+b(\cL_Xg)-2\vartheta g^{-1}$. Approximation in $H^1_{\rm loc}$ justifies the calculation. If $L'=0$, taking $v=1$ near $\supp w$ gives the divergence identity in \eqref{eq:pairgauge}. In local coordinates with a cutoff equal to one near the point in question, $-2S'^{ij}=L'(x^ix^j)-x^iL'x^j-x^jL'x^i=0$. It remains to extend $\mathscr Q=0$ from $\mathscr E$ to $\widetilde M^\circ$ with $L'=0$.

		Define a symmetric distribution kernel on $V^2$ by
		\[
		\langle\mathcal K,\eta\otimes\varphi\rangle
		=\langle LG\varphi,G\eta\rangle-\int_V(\eta \mathscr Q(G\varphi)+\varphi \mathscr Q(G\eta))\dd,
		\quad \eta,\varphi\in C_c^\infty(V).
		\]
		Here both variables carry $dV_g$. Since $GP\eta=\eta$,
		\[
		\langle\mathcal K,P\eta\otimes\varphi\rangle
		=\langle LG\varphi-P\mathscr Q(G\varphi)-\mathscr Q^t\varphi,\eta\rangle
		=\langle L'(G\varphi),\eta\rangle.
		\]
		Here $L'_xG$ denotes the kernel of $\varphi\mapsto L'(G\varphi)$. By symmetry, $P_x\mathcal K=L'_xG$ and $P_y\mathcal K=L'_yG$ on $V^2$ in distributions, including the diagonal. For $\varphi\in C_c^\infty(\mathscr E)$, $(G\varphi)|_M\in\cH_\Gamma$. By \eqref{eq:pair} and the vanishing of $\mathscr Q$ on $\mathscr E$, $\mathcal K=0$ on $\mathscr E^2$.

		If $L'=0$ on $V$, unique continuation for $P_x+P_y$ gives $\mathcal K=0$ on $V^2$. Testing the second variable against $\varphi\in C_c^\infty(\mathscr E)$ and using symmetry of $G$ gives
		\[
		\mathscr Q v_\varphi=z_\varphi\quad\text{on }V,\quad
		v_\varphi=G\varphi,\quad z_\varphi=GLv_\varphi\in H^1_0(\widetilde M).
		\]
		Fix a nonempty open set $\mathscr E_0\Subset\mathscr E$. By the duality argument in Lemma~\ref{lem:jets}\ref{item:jets-interior}, $v_\varphi$ with $\varphi\in C_c^\infty(\mathscr E_0)$ realize arbitrary one-jets at each point of $\widetilde M^\circ\setminus\mathscr E$, including points of $\Sigma$. Solving $\mathscr Q v_\varphi=z_\varphi$ for a local basis of one-jets determines $(\vartheta,X)$ independently of $V$. The operators agree on overlaps and define $\mathscr Q$ on the union $O$ of all such $V$ with $L'=0$. Connectedness gives $\mathcal K=0$ on $O^2$.

		Suppose $O\ne\widetilde M^\circ$. Take a coordinate ball in $O$ touching $\partial O$ at $x_0\in\widetilde M^\circ$. Choose $\varphi_0,\ldots,\varphi_n\in C_c^\infty(\mathscr E_0)$ so that $v_{\varphi_0},\ldots,v_{\varphi_n}$ have one-jets $(1,0),(0,dx^1),\ldots,(0,dx^n)$ at $x_0$. Put $r=v_{\varphi_0}$ and $y^i=v_{\varphi_i}/r$ for $1\le i\le n$. Since $y^i(x_0)=0$ and $dy^i(x_0)=dx^i$, the quotients give coordinates on a neighborhood $U\Subset\widetilde M^\circ\setminus\overline{\mathscr E_0}$ with $r>0$ on $\overline U$. The one-jets of $r,ry^1,\ldots,ry^n$ form a basis on $U$. Solving $\mathscr Q v_{\varphi_i}=z_{\varphi_i}$ for $0\le i\le n$ extends $\mathscr Q$ to $O\cup U$ with $H^1_{\rm loc}$ coefficients and defines $\mathcal K$ on $(O\cup U)^2$. Since $Pv_{\varphi_i}=0$ on $U$, we have $L'v_{\varphi_i}=Lv_{\varphi_i}-Pz_{\varphi_i}=0$ there.

		Write $dV_g=\mu\,dy$ in the quotient coordinates. For $v,w\in C_c^\infty(U)$ subtract $\langle L'r,rvw\rangle=0$ from $\langle L'(rv),rw\rangle$ in \eqref{eq:pairres}. Both lower order terms contain $d(r^2vw)$ and cancel. Symmetry of $S'$ cancels the terms involving $dr$, leaving $\langle L'(rv),rw\rangle=\int_U r^2 S'(dv,dw)\dd$. The same calculation applies to $P$ since $Pr=0$. Relative to Lebesgue measure the two formally symmetric operators are
		\[
		\widehat P=\mu rP(r\,\cdot)=-\partial_i(r^2\mu g^{ij}\partial_j),\quad
		\widehat L=\mu rL'(r\,\cdot)=-\partial_i(\widehat S^{ij}\partial_j),\quad \widehat S^{ij}=r^2\mu S'^{ij}.
		\]
		Both operators annihilate $y^j$ since $ry^j=v_{\varphi_j}$. For $\widehat g=r^{4/(n-2)}g$ we have $\sqrt{\det\widehat g}\,\widehat g^{ij}=r^2\mu g^{ij}$, so the coordinates are harmonic for $\widehat g$. From $\widehat L y^j=0$ we obtain $\partial_i\widehat S^{ij}=0$ in distributions and $\widehat L=-\widehat S^{ij}\partial_{ij}$ on test functions, with $\widehat S$ a symmetric $L^2$ matrix density.

		For $A=G,\mathcal K$, let $\widehat A(x,y)=A(x,y)/(r(x)r(y))$ in these coordinates. Relative to Lebesgue measure, $\widehat A f=r^{-1}A(f/(\mu r))$ for tests extended by zero. In particular, $\widehat G$ is locally bounded on $L^2$, $\widehat P\widehat Gf=f$ for $f\in L_c^2(U)$ and $\widehat G\widehat Pv=r^{-1}GP(rv)=v$ for $v\in H_c^2(U)$, where $c$ denotes compact support. Off the diagonal,
		\[
			\widehat P_y\widehat{\mathcal K}=\frac{\mu(y)r(y)}{r(x)}L'_yG=\widehat L_y\widehat G
		\]
		and likewise in $x$. The right hand sides are locally in $L^2$ since $\widehat G$ is smooth off the diagonal and $\widehat L=-\widehat S^{ij}\partial_{ij}$. Elliptic regularity for $\widehat P_x+\widehat P_y$ gives $\widehat{\mathcal K}\in H^2_{\rm loc}$ there.

		Let $W$ be the intersection of $U$ with the ball. In the quotient coordinates the sphere is a smooth hypersurface through zero. Off the diagonal, set $H=\widehat{\mathcal K}$ on $W\times U$ and $H=0$ on $U\times W$. The definitions agree on the overlap since $\mathcal K=0$ on $O^2$. As $\widehat S=0$ on $W$, we have $\widehat P_xH=0$ and $\widehat P_y^tH=\widehat L_y^t\widehat G$ on both sets. By \cite[Theorem~2.1(ii)]{CFKU} with $\mathcal A_1=\mathcal A_2=\widehat P$, $B=\widehat L$ and $C=\widehat S$, we obtain $\widehat L=0$ near $x_0$. For tests $f,h$ supported there, $\langle L'f,h\rangle=\langle\widehat L(f/r),h/r\rangle=0$. This extends the region where $L'=0$ beyond $O$, a contradiction.

		With $L'=0$ on $\widetilde M^\circ$, \eqref{eq:pairgauge} follows across $\Sigma$. The coefficients $X,\vartheta$ vanish on $\mathscr E$ and have zero trace on $\Sigma$. If $S=\varpi g^{-1}$, the trace-free part gives $\mathcal D X=0$ on $\widetilde M^\circ$. Since $X|_{\mathscr E}=0$, Step~4 of the proof of Proposition~\ref{prop:principal} gives $X=0$. The zero extension of $\varpi$ equals $2\vartheta$, proving \eqref{eq:scalarpair}.
	\end{proof}

	\subsection{The kernel at an arbitrary order}\label{sec:homogeneous}

	For a skew-symmetric contravariant two-tensor $K$, the symmetry of the Christoffel symbols gives $(\Div_g K)^j=\nabla_i K^{ij}=\mu^{-1}\partial_i(\mu K^{ij})$. For $K_*\in L^2$ we interpret $\Div_g K_*=0$ and $\nu^\flat K_*|_\Gamma=0$ together as $\nabla_i K_*^{ij}=0$ in distributions in $M^\circ$ and across every $\Sigma\Subset\Gamma$ after extension by zero.

	\begin{theorem}\label{thm:hom}
		Fix $k\in\N$, $k\ge2$. Let $H(x,s,p)\in T_xM$ be a homogeneous polynomial of degree $k$ in $(s,p)$ with $L^2$ coefficients and $H(x,s,0)=0$. Then
		\begin{equation}\label{eq:hom}
			\int_M dw(H(x,u,du))\dd=0,\quad u,w\in\cH_\Gamma,
		\end{equation}
		if and only if $H$ admits the representation
		\begin{equation}\label{eq:homkernel}
			H(x,s,p)=s^{k-1}b(\cL_Yg)p-(k-1)s^{k-2}|p|_g^2Y+s^{k-1}K_*p,
		\end{equation}
		for some $Y\in H^1(M;TM)$ and skew-symmetric $K_*\in L^2(M;TM\otimes TM)$ with $Y|_\Gamma=0$, $\Div_g K_*=0$ and $\nu^\flat K_*|_\Gamma=0$. The identity holds coefficientwise a.e. Both $Y$ and $K_*$ are unique and are smooth if the coefficients of $H$ are smooth.
	\end{theorem}

	\begin{proof}
		Write $H_Y$ for the first two terms in \eqref{eq:homkernel}. For $u,w\in\cH_\Gamma$, put $V=u^{k-1}Y$. By \eqref{eq:b}, $H_Y(x,u,du)=b(\cL_Vg)du$. Since $u,w$ are harmonic, the weak product rule gives
		\[
		dw(H_Y(x,u,du))=\Div_g(\langle du,dw\rangle_g V-du(V)\nabla_g w-dw(V)\nabla_g u).
		\]
		The trace of $V\in H^1(M;TM)$ vanishes on $\partial M$ since $Y|_\Gamma=0$ and $u|_{\partial M\setminus\Gamma}=0$. Integration gives \eqref{eq:hom} for $H_Y$.

		Extend $K_*$ by zero and $u$ smoothly across each $\Sigma\Subset\Gamma$. By skew-symmetry $\Div_g(K_*du)=du(\Div_g K_*)=0$ in $M^\circ$ and across $\Sigma$, so $K_*du$ has zero weak normal trace on $\Gamma$. Since $du(K_*du)=0$ and $(wu^{k-1})|_{\partial M}\in C_c^\infty(\Gamma)$, Green's formula gives
		\[
		\int_M u^{k-1}dw(K_*du)\dd=\int_M d(wu^{k-1})(K_*du)\dd=0.
		\]
		
		\medskip

		{\it Step 1. Determination of the trace-free part.} Conversely, fix $u\in\cH_\Gamma$. Differentiating \eqref{eq:hom} along $u+\tau v$ at $\tau=0$ gives
		\[
		\int_M dw(D_pH(x,u,du)[dv]+v\partial_sH(x,u,du))\dd=0.
		\]
		Write $S=\sympart D_pH$, $B=\partial_sH$ and $\mathring S=(S^{\flat\flat})^0$. Averaging in $v,w$ gives \eqref{eq:pair} with $S,B$ evaluated at $(x,u,du)$. Replace $u$ by $u+\tau h$ for $h\in\cH_\Gamma$. The coefficients of $\tau$ in $S,B$ again satisfy \eqref{eq:pair}. Since $(b(\cL_Xg)^{\flat\flat})^0=-\mathcal D X$, Lemma~\ref{lem:pair} gives, for each patch $\Sigma$ in the lemma, a field $X_h\in H^1_{\rm loc}(M^\circ\cup\Sigma;TM)$ with zero trace on $\Sigma$ satisfying
		\[
		\mathcal D X_h=D_p\mathring S(x,u,du)[dh]+\partial_s \mathring S(x,u,du)h.
		\]
		Proposition~\ref{prop:principal} now gives $W_u\in H^1(M;TM)$ with zero trace on $\Sigma$ such that
		\[
		D_p\mathring S(x,u,du)[\xi]=\mathcal E_\xi W_u^\flat,\quad \partial_s \mathring S(x,u,du)=\mathcal D W_u,
		\]
		where $\mathcal E_\xi$ is the trace-free symbol. Contracting $D_p\mathring S$ as in Proposition~\ref{prop:principal} gives $W_u=W(x,u,du)$ for a homogeneous polynomial $W$ of degree $k-2$ with $L^2$ coefficients. The contraction is independent of $\Sigma$, so $W_u|_\Gamma=0$.

		Write $\partial_h$ for differentiation in $u$ along $h\in\cH_\Gamma$. The two identities for $W_u$ give $\partial_h\mathring S(x,u,du)=\mathcal D(hW_u)$. For $v\in\cH_\Gamma$, commuting the variations in $h,v$ gives
		\[
			\mathcal D(h\partial_vW_u-v\partial_hW_u)=0.
		\]
		By polynomial interpolation, $\partial_vW_u$ is a finite linear combination of $W_{u+\tau v}$ and belongs to $H^1$ with zero trace on $\Gamma$. The zero trace argument in Proposition~\ref{prop:principal} yields $h\partial_vW_u=v\partial_hW_u$. The terms involving $\partial_s W$ cancel, giving
		\[
		hD_pW(x,u,du)[dv]=vD_pW(x,u,du)[dh].
		\]

		Before prescribing jets, expand all spatial derivatives by the product rule. Constant linear combinations of the functions in Lemma~\ref{lem:jets}\ref{item:jets-local} give a polynomial identity with distributional coefficients. Each coefficient vanishes, so we may now replace the constants by smooth multipliers from a local right inverse of the jet matrix on compatible jets. No derivative falls on these multipliers. At $x_0\in\Sigma$ take $\mathscr E_0\Subset\mathscr E$ as in Lemma~\ref{lem:pair}. Since $x_0\in\widetilde M^\circ\setminus\overline{\mathscr E_0}$, the proof of Lemma~\ref{lem:jets} gives a basis of harmonic two-jets at $x_0$ from $G\varphi$ with $\varphi\in C_c^\infty(\mathscr E_0)$. The same functions give a basis in a neighborhood crossing $\Sigma$. Taking $(h,dh)=(1,0)$, $(v,dv)=(0,\xi)$ and $(u,du)=(s,p)$ gives $D_pW(x,s,p)[\xi]=0$.

		By homogeneity, $W=-(k-1)s^{k-2}Y$ for some $Y\in L^2(M;TM)$. Since $H$ is homogeneous of degree $k$ in $(s,p)$, we have $\mathring S(x,tu,t\,du)=t^{k-1}\mathring S(x,u,du)$. Differentiating with respect to $t$ at $t=1$ and using the two identities for $W_u$, we obtain
		\[
		\begin{aligned}
			(k-1)\mathring S(x,u,du)
			&=D_p\mathring S(x,u,du)[du]+u\partial_s\mathring S(x,u,du)\\
			&=\mathcal E_{du}W_u^\flat+u\mathcal D W_u=\mathcal D(uW_u)=-(k-1)\mathcal D(u^{k-1}Y).
		\end{aligned}
		\]
		Dividing by $k-1$ and applying the product rule in distributions, we obtain
		\[
		\mathring S(x,u,du)=-\mathcal D(u^{k-1}Y)=-u^{k-1}\mathcal D Y-(k-1)u^{k-2}\mathcal E_{du}Y^\flat.
		\]
		By Lemma~\ref{lem:jets}\ref{item:jets-local} with $N=1$, we can choose smooth functions $c_\ell$ locally such that $\sum_\ell c_\ell(u_\ell,du_\ell)=(1,0)$. Substituting these multipliers into the polynomial identity as above gives $\mathcal D Y=-\mathring S(x,1,0)\in L^2$, since $\mathcal E_0=0$ and $H$ has $L^2$ coefficients. Step~4 of the proof of Proposition~\ref{prop:principal} gives $Y\in H^1(M;TM)$. On each relatively compact subpatch of $\Gamma$ choose $u\in\cH_\Gamma$ with trace $1$ there. Since $W_u=-(k-1)u^{k-2}Y$ has zero trace on $\Gamma$, so does $Y$. For arbitrary $(u,du)=(s,p)$ we obtain
		\[
		\mathring S=-s^{k-1}\mathcal D Y-(k-1)s^{k-2}\mathcal E_pY^\flat=((\sympart D_pH_Y)^{\flat\flat})^0.
		\]
		
		\medskip

		{\it Step 2. The scalar and skew parts.} Set $\widetilde H=H-H_Y$, then $\widetilde H$ satisfies \eqref{eq:hom} and $\sympart D_p\widetilde H=\varpi g^{-1}$ for a scalar polynomial $\varpi$. Write $\varpi_u=\varpi(x,u,du)$ and $Z_u=D_p\varpi(x,u,du)$. Applying \eqref{eq:scalarpair} to the symmetrized linearization gives $\Delta_g\varpi_u=\Div_g(\partial_s\widetilde H(x,u,du))$ in $M^\circ$ and across $\Sigma$ after extension of the coefficients by zero. Differentiating along $h\in\cH_\Gamma$ gives, at $(x,u,du)$,
		\[
			\Delta_g(h\partial_s\varpi+dh(Z_u))=\Div_g(h\partial_s^2\widetilde H+D_p\partial_s\widetilde H[dh]).
		\]
		Across $\Sigma$ extend $u$ smoothly and choose $h$ harmonic across the patch. To eliminate third derivatives of $h$, use $\nabla^i\nabla_i dh=d\Delta_g h+\operatorname{Ric}_g(\nabla_g h,\cdot)=\operatorname{Ric}_g(\nabla_g h,\cdot)$, where $\operatorname{Ric}_g$ is the Ricci tensor. Expanding and prescribing $(h,dh,\nabla^2h)=(0,0,Q)$ with $\tr_gQ=0$ leaves
		\[
			2\nabla^i Z_u^jQ_{ij}=(\sympart D_p\partial_s\widetilde H)^{ij}Q_{ij}=\partial_s\varpi\,\tr_g Q=0.
		\]
		Varying the trace-free symmetric tensor $Q$ gives $\mathcal D Z_u=0$ in $M^\circ$ and across $\Sigma$. Elliptic regularity and vanishing on the exterior side give $Z_u=0$ as in Proposition~\ref{prop:principal}.

		Varying $(u,du)$ gives $D_p\varpi=0$, so $\varpi=s^{k-1}\varpi_0$. Expand the equation for $\Delta_g\varpi_u$ before prescribing $(u,du,\nabla^2u)=(1,0,0)$. All terms containing $du$ or $\nabla^2u$ vanish, leaving $\Delta_g\varpi_0=\Div_g(\partial_s\widetilde H(\cdot,1,0))=0$ in $M^\circ$ and across $\Sigma$, since the zero extension of $\widetilde H(\cdot,s,0)$ vanishes identically for every $s$. Unique continuation gives $\varpi_0=0$.

		Since $\sympart D_p\widetilde H=0$, \eqref{eq:secondZ} in $p$ gives $D_p^2\widetilde H=0$. By homogeneity and $\widetilde H(x,s,0)=0$, $\widetilde H=s^{k-1}K_*p$ with $K_*$ skew-symmetric. The divergence identity reduces to $(k-1)u^{k-2}du(\Div_g K_*)=0$ by skew-symmetry. Prescribing $(u,du)=(1,p)$ gives $\Div_g K_*=0$ in the interior and across every $\Sigma$. The quadratic term of $H(x,1,p)$ determines $Y$, while $K_*=\skewpart D_pH(x,1,0)$. Both fields are smooth for smooth $H$.
	\end{proof}

	\subsection{The second linearization}\label{sec:mixed}

	Let $A_J=\partial_sD_pJ(x,0,0)$ and $\mathsf C_J=D_p^2J(x,0,0)$. For $u,v,w\in\cH_\Gamma$, the second linearization at zero on the traces of $u,v$, paired with the trace of $w$, gives
	\begin{equation}\label{eq:introsecond}
		\int_M(\mathsf C_J(dw,du,dv)+A_J(dw,d(uv)))\dd,
	\end{equation}
	where $\mathsf C_J(\theta,\xi,\eta)=\theta(\mathsf C_J[\xi,\eta])$ and $A_J(\theta,\xi)=\theta(A_J\xi)$. Indeed, the two mixed terms in the second derivative of \eqref{eq:weak} combine by $u\,dv+v\,du=d(uv)$. The mixed second variation $z$ of the solution has zero trace, so $\int_M\langle dz,dw\rangle_g\dd=0$ by harmonicity of $w$.

	After identifying the metrics, put $\delta A=A_{J_1}-A_{J_2}$ and $\delta\mathsf C=\mathsf C_{J_1}-\mathsf C_{J_2}$. By \eqref{eq:introsecond}, the second linearizations agree if and only if
	\begin{equation}\label{eq:mixed}
		\int_M\delta\mathsf C(dw,du,dv)\dd=-\int_M\delta A(dw,d(uv))\dd
	\end{equation}
	for all $u,v,w\in\cH_\Gamma$.

	\begin{corollary}[Kernel of the second linearization]\label{thm:mixed}
		Let $\delta A\in L^2(M;\Sym^2 TM)$ and $\delta\mathsf C\in L^2(M;TM\otimes\Sym^2 TM)$. Then \eqref{eq:mixed} holds for all $u,v,w\in\cH_\Gamma$ if and only if, for some $Y\in H^1(M;TM)$ with zero trace on $\Gamma$,
		\begin{equation}\label{eq:gauge}
			\delta A=b(\cL_Yg),\quad \delta\mathsf C(\theta,\xi,\eta)=-2\theta(Y)\langle\xi,\eta\rangle_g.
		\end{equation}
		The field $Y$ is unique.
	\end{corollary}

	\begin{proof}
		For $H=s\,\delta A\,p+\delta\mathsf C[p,p]/2$, \eqref{eq:mixed} is the polarization of \eqref{eq:hom}. In \eqref{eq:homkernel} symmetry of $\delta A$ forces $K_*=0$. Comparing coefficients yields \eqref{eq:gauge}.
	\end{proof}

	\para{Quantities determined by the second linearization} For smooth $J$ define $V_J$ by
	\[
	\theta(V_J)=-\frac{1}{2n}\sum_{i=1}^n \mathsf C_J(\theta,e^i,e^i)
	\]
	in any orthonormal coframe $\{e^1,\ldots,e^n\}$. For symmetric $A_{J_1},A_{J_2}$, the second linearizations agree if and only if the three quantities
	\begin{equation}\label{eq:invariants}
		\mathsf C_J+2V_J\otimes g^{-1},\quad A_J-b(\cL_{V_J}g),\quad V_J|_\Gamma
	\end{equation}
	coincide for $J_1$ and $J_2$. Contracting \eqref{eq:gauge} in the last two arguments gives $Y=V_{J_1}-V_{J_2}$. Conversely, for this choice of $Y$, equality in \eqref{eq:invariants} gives \eqref{eq:gauge} and $Y|_\Gamma=0$.

	\begin{corollary}\label{cor:observable}
		Let $\delta A$ and $\delta\mathsf C$ be as in Corollary~\ref{thm:mixed} and suppose that \eqref{eq:mixed} holds. Then $\delta A=0$ if and only if $\delta\mathsf C=0$. Moreover, both vanish when $\delta\mathsf C$ is fully symmetric.
	\end{corollary}

	\begin{proof}
		By \eqref{eq:gauge}, $\delta\mathsf C=0$ forces $Y=0$, while $\delta A=0$ makes $Y$ a Killing field with zero trace on $\Gamma$. The argument in Step~4 of Proposition~\ref{prop:principal} gives $Y=0$. In the fully symmetric case, choose a unit covector $\xi$ orthogonal to a given covector $\theta$. By \eqref{eq:gauge}, $-2\theta(Y)=\delta\mathsf C(\theta,\xi,\xi)=\delta\mathsf C(\xi,\theta,\xi)=0$.
	\end{proof}

	We call $J$ \emph{variational in $p$} if $J=D_p\mathscr W$ for a smooth scalar function $\mathscr W(x,s,p)$. Equivalently, $D_pJ$ is symmetric for all small $(s,p)$, as seen by taking $\mathscr W=\int_0^1p(J(x,s,\theta p))\,d\theta$. In this case $A_J$ is symmetric and $\mathsf C_J$ is fully symmetric. Corollary~\ref{cor:observable} gives both coefficients from the second linearization.

	\subsection{Changes of coordinates and finite order determination}

	Put $E=d_xF(x,s)$, $\dot F=\partial_sF$, $V_0=E^{-1}\dot F$ and $R=\Id+V_0\otimes p$, where $(V_0\otimes p)V=p(V)V_0$. In \eqref{graph}, $D=E+\dot F\otimes p=ER$. For small $|s|+|p|_g$ we have $\det R=1+p(V_0)>0$ and $R^{-t}p=p/(1+p(V_0))$. With $\rho=F_s^*dV_g/dV_g$ we obtain
	\begin{equation}\label{eq:factorgraph}
		J^F(x,s,p)=\rho(1+p(V_0)) R^{-1}E^{-1}J\Big(F(x,s),s,\frac{E^{-t}p}{1+p(V_0)}\Big).
	\end{equation}

	A displacement of order $s^{k-1}$ produces both terms involving $Y$ in \eqref{eq:homkernel} and preserves the lower order coefficients.

	\begin{proposition}\label{prop:exact}
		For $F$ as in \eqref{graph}, $J^F$ satisfies \eqref{normal} and $\Lambda_{J^F}^\Gamma=\Lambda_J^\Gamma$ on $\cU_{\epsilon_0}$ for some $\epsilon_0>0$. If $F_s(x)=x+s^{k-1}Y(x)+O(s^k)$ in coordinates for $k\in\N$, $k\ge2$, then
		\begin{equation}\label{eq:update}
			J^F-J=s^{k-1}b(\cL_Yg)p-(k-1)s^{k-2}|p|_g^2Y+O((|s|+|p|_g)^{k+1}).
		\end{equation}
		Every smooth $Y$ vanishing on $\Gamma$ occurs in \eqref{eq:update}.
	\end{proposition}

	\begin{proof}
		Extend $g,J$ smoothly to a closed manifold containing $M$, preserving \eqref{normal}. Integrating $D_pJ-g^{-1}$ from $0$ to $p$ gives $J=p^\sharp+A_*(x,s,p)p$ with $A_*(x,0,0)=0$. For any smooth extension $\widetilde A_*$ use $\widetilde A_*(x,s,p)-\widetilde A_*(x,0,0)$ as the extended coefficient. Since $F_0=\Id$, \eqref{graph} gives \eqref{normal} for $J^F$.

		Let $u$ be the small solution for $J^F$. The map $\Psi_u(x)=F(x,u(x))$ fixes $\partial M$ since $F_s|_\Gamma=\Id$, $F_0=\Id$ and $u=0$ on $\partial M\setminus\Gamma$. For a family on the closed extension, extend $u$ with small $C^{2,\alpha}$ norm. The maps $\Psi_{\tau u}$, $0\le\tau\le1$, are $C^1$-close to $\Id$ and form an isotopy fixing $\partial M$, so they preserve $M$. For a family on $M$, the boundary-fixing local diffeomorphism $\Psi_u$ is a covering of degree one.

		Put $v=u\circ\Psi_u^{-1}$. At $(s,p)=(u,du)$, $d\Psi_u=ER$ and $dv|_{\Psi_u(x)}=E^{-t}p/(1+p(V_0))$. Changing variables gives
		\begin{equation}\label{eq:change}
			\int_M d\varphi(J(x,v,dv))\dd
			=\int_M d(\varphi\circ\Psi_u)(J^F(x,u,du))\dd.
		\end{equation}
		Since $\Psi_u$ fixes $\partial M$, composition with $\Psi_u$ preserves boundary traces. The right hand side of \eqref{eq:change} vanishes for $\varphi$ of zero trace, so $v$ solves the equation for $J$ with the same trace as $u$. The uniform $C^{2,\alpha}$ bound on $\Psi_u^{-1}$ ensures that $v$ lies in the neighborhood of uniqueness. Equality of the local DN maps follows from \eqref{eq:change} by allowing arbitrary traces $\varphi|_{\partial M}\in C_c^\infty(\Gamma)$.

		Write $J_0=p^\sharp$ and $g_s=F_s^*g$. Substituting $R^{-1}=\Id-V_0\otimes p/(1+p(V_0))$ into \eqref{eq:factorgraph} gives
		\begin{equation}\label{eq:lineargraph}
			J_0^F=\rho\Big(g_s^{-1} p-\frac{g_s^{-1}(p,p)}{1+p(V_0)}V_0\Big).
		\end{equation}
		By \eqref{eq:b}, $\rho g_s^{-1}=g^{-1}+s^{k-1}b(\cL_Yg)+O(s^k)$, and $V_0=(k-1)s^{k-2}Y+O(s^{k-1})$. Substitution in \eqref{eq:lineargraph} proves \eqref{eq:update} for $J_0$. Set $\delta=|s|+|p|_g$. In \eqref{graph} the base point and the prefactor change by $O(\delta^{k-1})$, and the covector changes by $O(\delta^k)$. Since $J-J_0$ vanishes to second order, its contribution to $J^F-J$ is $O(\delta^{k-1}\delta^2+\delta^k\delta)=O(\delta^{k+1})$. For a prescribed $Y$ vanishing on $\Gamma$, use the flow of a smooth extension of $Y$ at time $s^{k-1}$.
	\end{proof}

	For $J_0(x,p)=p^\sharp$, let $F_s$ be the flow of a smooth vector field $Y$ compactly supported in $M^\circ$. By \eqref{eq:lineargraph}, the quadratic part of $J_0^F-J_0$ is
	\[
	s\frac{d}{dr}\Big|_{r=0}\Big(\frac{F_r^*dV_g}{dV_g}(F_r^*g)^{-1}\Big)p-|p|_g^2Y.
	\]
	The first term comes from the variation of $(F_s^*g)^{-1}dV_{F_s^*g}$ and the second from differentiating $F(x,u(x))$ along the graph. Together they give \eqref{eq:gauge}. A fixed change of coordinates preserves linearity in $p$. For $Y\not\equiv0$ neither term vanishes identically, since $b(\cL_Yg)=0$ and $Y|_\Gamma=0$ would give $Y=0$ by Proposition~\ref{prop:principal} and its proof.

	In Section~\ref{sec:smooth} we also change the dependent variable. Let $(x,s)\mapsto(F(x,s),T(x,s))$ be a smooth local change of variables and write $\dot T=\partial_sT$. For $p\in T_x^*M$ put
	\begin{equation}\label{DT}
		D(p)=E+\dot F\otimes p,\quad q(p)=D(p)^{-t}(d_xT+\dot T\,p),
	\end{equation}
	where $D(p):T_xM\to T_{F(x,s)}M$ is assumed invertible and $q(p)\in T^*_{F(x,s)}M$. Write $D=D(p)$, $q=q(p)$ and $\omega=\operatorname{Jac}_g D$. Set $J^{F,T}=\omega D^{-1}J(F,T,q)$. Taking $T=s$ gives \eqref{graph}.

	Put $\lambda=\dot T-q(\dot F)$ and $V_p=D^{-1}\dot F$, consistent with $V_0$ above. For a variation $\delta p=\xi$ at fixed $(x,s)$, \eqref{DT} gives $\delta D=\dot F\otimes\xi$ and $\delta\omega=\omega\xi(V_p)$. Differentiating $D^tq=d_xT+\dot T p$ gives $\delta q=\lambda D^{-t}\xi$. Using $\delta(D^{-1})=-D^{-1}(\delta D)D^{-1}$, we obtain
	\begin{equation}\label{fluxder}
		D_p J^{F,T}[\xi]=\xi(V_p)J^{F,T}-\xi(J^{F,T})V_p+\omega\lambda D^{-1}D_pJ(F,T,q)D^{-t}\xi.
	\end{equation}
	The first two terms form a skew-symmetric map of $\xi$. For $T=s$ with $E$ invertible and $1+p(V_0)>0$, we have $D=ER$, $\omega=\rho(1+p(V_0))$ and $\lambda=1/(1+p(V_0))$. Writing $S_J=\sympart D_pJ$ gives
	\begin{equation}\label{eq:sympull}
		S_{J^F}(x,s,p)=\rho R^{-1}E^{-1} S_J\left(F,s,\frac{E^{-t}p}{1+p(V_0)}\right)E^{-t}R^{-t}.
	\end{equation}

	\begin{proof}[Proof of Theorem~\ref{thm:finite}]
		Identify the manifolds by the first linearization as in Section~\ref{sec:recovery}. By Proposition~\ref{prop:exact} and \eqref{eq:skew}, $J_2^F-Kp$ and $J_2$ give the same measurements.

		Assume the linearizations agree through order $N$. Start with $F_s=\Id$ and $K=0$. For $2\le k\le N$, suppose $\widetilde J_2=J_2^F-Kp$ satisfies $t_{k-1}\widetilde J_2=t_{k-1}J_1$. By \eqref{eq:comparison}, $H=t_k(J_1-\widetilde J_2)$ satisfies \eqref{eq:hom}. Theorem~\ref{thm:hom} gives $H=H_Y+s^{k-1}K_*p$ with smooth $Y,K_*$.

		Let $\Upsilon_s$ be the flow of an extension of $Y$ at time $s^{k-1}$. Replace $F_s$ by $F_s\circ\Upsilon_s$ and $K$ by $K-s^{k-1}K_*$. With $D_F=d_xF+\dot F\otimes p$, $D_\Upsilon=d_x\Upsilon+\partial_s\Upsilon\otimes p$ and $q_\Upsilon=D_\Upsilon^{-t}p$, the chain rule gives $D_{F\circ\Upsilon}(x,s,p)=D_F(\Upsilon(x,s),s,q_\Upsilon)D_\Upsilon(x,s,p)$. By multiplicativity of the volume Jacobian in \eqref{graph}, $(J_2^F)^\Upsilon=J_2^{F\circ\Upsilon}$ with the same extension of $J_2$. Applying \eqref{eq:update} to $J_2^F$ yields
		\[
		J_2^{F\circ \Upsilon}-(K-s^{k-1}K_*)p=\widetilde J_2+H+O((|s|+|p|_g)^{k+1}).
		\]
		The change of coordinates acts only on $J_2^F$, leaving $K$ defined on $M$. Each step preserves the measurements and gives agreement through degree $k$. This proves \eqref{eq:finite} by induction. Conversely, \eqref{eq:finite} gives equality of the first $N$ linearizations by Lemma~\ref{lem:comparison} and polarization.

		\para{Symmetry of $D_pJ$} If $D_pJ_j(x,s,0)$ are symmetric, so is $D_pJ_2^F(x,s,0)$ by \eqref{graph} at each interior point for small $s$. The skew part of the coefficient linear in $p$ in \eqref{eq:finite} gives $K=0$. Suppose now $D_pJ_j(x,s,p)$ are symmetric for all small $(s,p)$. If $H=t_k(J_1-J_2)$ is the first nonzero term of degree $k\le N$, then \eqref{eq:comparison} and Theorem~\ref{thm:hom} give \eqref{eq:homkernel}. By symmetry, $K_*=\skewpart D_pH(x,1,0)=0$ and $D_pH(x,1,p)=b(\cL_Yg)-2(k-1)Y\otimes p^\sharp$ is symmetric for every $p$. This forces $Y=0$, contradicting $H\ne0$.

		\para{Uniqueness of the transformation to finite order} By \eqref{normal}, $S_J$ is positive definite for small $(s,p)$. For $g_x^\flat:T_xM\to T_x^*M$, $V\mapsto V^\flat$, define the vector field
		\begin{equation}\label{Z}
			Z_J(x,s)=\tfrac12 D_p\log\det(S_J(x,s,p)\circ g_x^\flat)|_{p=0}.
		\end{equation}
		In \eqref{eq:sympull} the two factors involving $R$ contribute $-2\log(1+p(V_0))$ to the logarithm of the determinant. The factors $\rho,E$ and $g_x^\flat$ are independent of $p$. Differentiating at $p=0$ gives $Z_{J^F}=E^{-1}Z_J(F,s)-V_0$.

		Taking the symmetric part of the derivative in $p$ eliminates $K$ in \eqref{eq:finite}. Since \eqref{Z} uses two derivatives in $p$, the two sides of
		\begin{equation}\label{eq:recF}
			\dot F(x,s)+E(x,s)Z_{J_1}(x,s)=Z_{J_2}(F(x,s),s)
		\end{equation}
		agree through degree $N-2$ in $s$. In the coefficient of $s^\ell$ only $\dot F$ involves $\partial_s^{\ell+1}F(x,0)$. Starting with $F_0=\Id$, we determine these derivatives successively for $0\le\ell\le N-2$. The Taylor polynomial of $\rho E^{-1}D_pJ_2(F,s,0)E^{-t}-D_pJ_1(x,s,0)$ through degree $N-1$ in $s$ gives $K$. The recursion proves uniqueness and consistency at different orders.
	\end{proof}

	\section{Determination of the nonlinearity on the attainable set}\label{sec:smooth}

	Identify the manifolds by the first linearization as in Section~\ref{sec:recovery}. \phantomsection\label{def:attainable}For $j=1,2$ define the \emph{attainable set} $\cA_j(\epsilon)$ and its projection $\cP_j(\epsilon)$ by
	\begin{align*}
		\cA_j(\epsilon)&=\{(x,u_{j,f}(x),du_{j,f}(x)):x\in\MG,\ f\in\cU_\epsilon\},\\
		\cP_j(\epsilon)&=\{(x,u_{j,f}(x)):x\in\MG,\ f\in\cU_\epsilon\}.
	\end{align*}
	Both sets are relatively open over $\MG$ for small $\epsilon$ by Lemma~\ref{jets} and the inverse function theorem. The fiber over $(x,s)$ consists of all $du_{j,f}(x)$ with $f\in\cU_\epsilon$ and $u_{j,f}(x)=s$. Near the unobserved boundary the fiber may omit zero, preventing direct use of $J_j(x,s,0)=0$.

	Let $(F,T):\cP_1(\epsilon)\to\cP_2(\epsilon)$ be a smooth diffeomorphism fixing the zero section and all points over $\Gamma$. We call $(F,T)$ \emph{admissible} if for each $f\in\cU_\epsilon$, $\Phi_f=F(\cdot,u_{1,f})$ extends to a diffeomorphism of $M$ fixing $\Gamma$ and $\widetilde u_f=T(\cdot,u_{1,f})\circ\Phi_f^{-1}$ extends to a function with trace $f$ in the $C^{2,\alpha}(M)$ neighborhood of uniqueness for $J_2$. At $(s,p)=(u_{1,f}(x),du_{1,f}(x))$, the chain rule gives $D(p)=d\Phi_f(x)$ and $q(p)=d\widetilde u_f(\Phi_f(x))$ in \eqref{DT}. In particular, $J_2^{F,T}=\omega D^{-1}J_2(F,T,q)$ is defined on $\cA_1(\epsilon)$.

	When $T$ depends on $x$, $q(0)$ need not vanish even if $D(0)$ is invertible. Consider an affine term $H_0(x,s)+K(x,s)p$ with $K^t=-K$. Relative to $dx$ the coefficients of the affine term in \cite{Jin} are $\mu H_0$ and $\mu K$. Put $\Div_x H_0=\mu^{-1}\partial_i(\mu H_0^i)$ at fixed $s$. Skew symmetry gives $\Div_g(H_0(x,u)+K(x,u)du)=\Div_x H_0+du(\partial_s H_0+\Div_x K)$ at $s=u(x)$. The divergence in $M^\circ$ and the normal flux on $\Gamma$ vanish if
	\begin{equation}\label{null}
		\Div_x H_0=0,\quad \Div_x K+\partial_s H_0=0,\quad
		\nu^\flat H_0|_\Gamma=0,\quad \nu^\flat K|_\Gamma=0.
	\end{equation}

	\begin{theorem}[Determination on the attainable set]\label{attain}
		The local DN maps agree near $f=0$ if and only if, for every sufficiently small $\epsilon>0$, the identity
		\begin{equation}\label{affine}
			J_2^{F,T}(x,s,p)=J_1(x,s,p)+H_0(x,s)+K(x,s)p\quad\text{on }\cA_1(\epsilon)
		\end{equation}
		holds for some admissible pair $(F,T)$ and smooth coefficients $H_0,K$ on $\cP_1(\epsilon)$ satisfying $K^t=-K$ and \eqref{null}. For each such $\epsilon$, the solution maps determine $(F,T)$ uniquely on $\cP_1(\epsilon)$ by
		\begin{equation}\label{match}
			u_{2,f}\circ\Phi_f=T(\cdot,u_{1,f})\quad\text{for all }f\in\cU_\epsilon.
		\end{equation}
	\end{theorem}

	Near the zero section over $\MG$, $F$ agrees with a family as in Theorem~\ref{germ}, and $H_0(x,0)=0$, $K(x,0)=0$. Analyticity in $p$ on a common ball gives $T=s$, $H_0=0$ and \eqref{simple} on a fixed ball over $\cP_1(\epsilon)$ (Corollary~\ref{cor:analyticp}). Symmetry of both $D_pJ_j$ gives $F(x,s)=x$, $H_0=0$ and $K=0$, but $T$ may still differ from $s$ (Corollary~\ref{var}).

	The main step is to show that the diffeomorphism $\Phi_f$ obtained by linearization satisfies $\Phi_f(x)=F(x,u_{1,f}(x))$.

	\subsection{Linearization at a small solution}\label{sec:lin}
	Fix $f$ in the common data ball of Section~\ref{sec:recovery}, where $\|u_{j,f}\|_{C^{2,\alpha}}\le C\|f\|_{C^{2,\alpha}}$ and the linearized Dirichlet operators are invertible.

	For $h\in C_c^\infty(\Gamma)$ put $v_j^h=\partial_\tau u_{j,f+\tau h}|_{\tau=0}=\partial_h u_{j,f}$. Suppress $j$ and evaluate $S=S_J$, $\Xi=\skewpart D_pJ$ and $B=\partial_sJ$ at $(x,u_f,du_f)$. Then $v=v^h$ solves
	\begin{equation}\label{eq:linearizedBVP}
		\begin{cases}
			Lv=0 & \text{in }M^\circ,\\
			v=h & \text{on }\partial M,
		\end{cases}
	\end{equation}
	where $L$ maps functions to densities. Set $\Sden=S\,dV_g$ and $\Bden=(B+\Div_g\Xi)\,dV_g$, taking the divergence after substitution of $(u_f,du_f)$ in $\Xi$. In local coordinates relative to $dx$,
	\begin{equation}\label{dens}
		Lv=-\partial_i(\mu(S^{ij}+\Xi^{ij})\partial_jv+\mu B^i v)=-\partial_i(\Sden^{ij}\partial_jv+\Bden^i v),
	\end{equation}
	with $\Sden=\mu S$ and $\Bden^j=\mu B^j+\partial_i(\mu\Xi^{ij})$. The second equality uses $\partial_j\partial_i(\mu\Xi^{ij})=0$. Write $L^t$ for the formal transpose under the bilinear pairing and $\mathbf n$ for the outward coordinate conormal.

	The antisymmetric part of the boundary pairing determines the tangential derivative by which the two fluxes in \eqref{dens} differ.

	\begin{lemma}\label{lin}
		Suppose the two local DN maps agree on $\cU_{\epsilon_0}$. For some $0<\epsilon\le\epsilon_0$ and every $f\in\cU_\epsilon$, a diffeomorphism $\Phi_f:M\to M$ fixing $\Gamma$ and a smooth positive function $a_f$ with $a_f|_\Gamma=1$ satisfy
		\begin{equation}\label{linid}
			\Phi_f^*\Sden_2=a_f\Sden_1,\quad v_1^h=a_f(v_2^h\circ\Phi_f)
		\end{equation}
		for all $h\in C_c^\infty(\Gamma)$. The pair $(\Phi_f,a_f)$ is unique, equals $(\Id,1)$ at $f=0$ and depends smoothly on the parameters of every smooth finite-dimensional family of data.
	\end{lemma}

	\begin{proof}
		In a boundary chart $(x',t)$ with $t>0$ in $M^\circ$ put $\mathbf n=-dt$. Since $\nu^\flat=\mathbf n/|dt|_g$ and $dS_g=\mu|dt|_g\,dx'$, the flux of a vector field $V$ is $\nu^\flat(V)\,dS_g=\mu\mathbf n_i V^i\,dx'$. At $t=0$ set $\mathsf W^a=\mathbf n_i\mu\Xi^{ia}$ for $1\le a<n$ and $\mathcal N h=\mathbf n_i(\Sden^{ij}\partial_jv+\Bden^i v)\,dx'$. Substituting the skew-symmetry identity $\mathbf n_j\partial_i(\mu\Xi^{ij})=-\partial_a\mathsf W^a$ in the flux formula gives
		\begin{equation}\label{tang}
			D\Lambda_J^\Gamma(f)h=\mathcal N h+\partial_a(\mathsf W^a h)\,dx'.
		\end{equation}
		Take $h_\pm=\tau^{-1/2}\chi e^{\pm\ii\tau x'\cdot\xi}$ with $\xi\in\R^{n-1}$ and $\chi\in C_c^\infty(\Gamma;\R)$ supported in the chart. Use the $\C$-bilinear pairing. As $\tau\to\infty$, interpolation gives $\|h_\pm\|_{H^{1/2}}\le C$ and $h_\pm\to0$ in $L^2$, so $h_\pm\rightharpoonup0$ in $H^{1/2}$. For $z\in H^1_0(M;\C)$, ellipticity, skew symmetry of $\Xi$ and the Poincar\'e inequality give $\operatorname{Re}\langle Lz,\overline z\rangle\ge(c-C\|B\|_\infty)\|dz\|_{L^2}^2$ by \eqref{dens}. Since $\|B\|_\infty=O(\|f\|_{C^{2,\alpha}})$, the solution operator is bounded from $H^{1/2}(\partial M)$ to $H^1(M)$. We obtain $v_\pm=v^{h_\pm}\rightharpoonup0$ in $H^1(M)$ and $v_\pm\to0$ in $L^2(M)$ by compactness. Symmetry of $\Sden$ gives
		\[
			\langle\mathcal N h_+,h_-\rangle-\langle\mathcal N h_-,h_+\rangle
			=\int_M\Bden^i(v_+\partial_i v_--v_-\partial_i v_+)\,dx=o(1).
		\]
		The tangential term in \eqref{tang} contributes $\int\mathsf W^a(h_-\partial_a h_+-h_+\partial_a h_-)\,dx'=2\ii\int\mathsf W^a\xi_a\chi^2\,dx'$. Equality of the linearized measurements and passage to the limit give $\int(\mathsf W_1^a-\mathsf W_2^a)\xi_a\chi^2\,dx'=0$ for all $\chi,\xi$. We obtain $\mathsf W_1=\mathsf W_2$ and $\mathcal N_1=\mathcal N_2$ on $\Gamma$.

		Define the metric $\gamma$ and one-form $\beta$ by $\gamma^{-1}dV_\gamma=\Sden$ and $2\beta^{\sharp_\gamma}dV_\gamma=\Bden$. Put $\ii\mathfrak a=\beta$. Choose a smooth $r>0$ with $r=1$ and $\partial_{\nu_\gamma}r=-\beta(\nu_\gamma)$ on $\partial M$ and set $\widetilde\gamma=r^{4/(n-2)}\gamma$. With $d_Aw=dw+\ii wA$ and $*$ the formal Hermitian adjoint for $\widetilde\gamma$, $\widetilde L:=rL(r\,\cdot)=dV_{\widetilde\gamma}(d_{\overline{\mathfrak a}}^*d_{\mathfrak a}+\widetilde Q)$ for some $\widetilde Q\in C^\infty(M;\C)$. Indeed, by \cite[(1.1)]{CFKU} the positive order terms on both sides are $-\partial_i(r^2\Sden^{ij}\partial_j w)-r^2\Bden^i\partial_i w$. By the choice of $r$, the magnetic conormal density of $w=v/r$ is
		\[
		(\partial_{\nu_{\widetilde\gamma}}w+\ii\mathfrak a(\nu_{\widetilde\gamma})w)dS_{\widetilde\gamma}
		=(\partial_{\nu_\gamma}v+2\beta(\nu_\gamma)v)dS_\gamma=\mathcal N h.
		\]

		Since both Dirichlet problems are invertible, the local Cauchy data sets equal the graph of the complexified $\mathcal N$. Write $(\Phi^*L)w=\Phi^*(L(w\circ\Phi^{-1}))$. By \cite[Theorem~1.1, (1.5)--(1.6)]{CFKU}, a diffeomorphism $\Phi$ fixing $\Gamma$ and functions $c_0,\kappa$ satisfy
		\[
		\Phi^*\widetilde\gamma_2=c_0^{4/(n-2)}\widetilde\gamma_1,\quad
		\Phi^*\widetilde L_2=(c_0/\kappa)\widetilde L_1(c_0\kappa\,\cdot).
		\]
		Here $c_0>0$ and $\kappa\in C^\infty(M;\C\setminus\{0\})$, with $c_0=\kappa=1$ and $dc_0=0$ on $\Gamma$. Since $\kappa^{-1}d\kappa=\Phi^*\beta_2-\beta_1$ is real, the phase of $\kappa$ is constant and $\kappa|_\Gamma=1$ gives $\kappa>0$. Put $a=c_0\kappa r_1/(r_2\circ\Phi)$ and $\kappa_*=a/\kappa^2$. Removing the factors $r_j$ gives $\Phi^*L_2=\kappa_*L_1(a\,\cdot)$. Since $L_j^t1=0$, we obtain $0=(\Phi^*L_2)^t1=aL_1^t(\kappa_*-1)$. On $\Gamma$, $\kappa_*=1$ and $d\Phi\,\nu_{\gamma_1}=\nu_{\gamma_2}$ by the metric identity. By the choice of $r_j$,
		\[
		\partial_{\nu_{\gamma_1}}\log \kappa_*
		=(\partial_{\nu_{\gamma_1}}r_1+\beta_1(\nu_{\gamma_1}))
		-(\partial_{\nu_{\gamma_2}}r_2+\beta_2(\nu_{\gamma_2}))=0.
		\]
		Extending $\kappa_*-1$ by zero across a boundary patch and applying unique continuation gives $\kappa_*=1$. Comparing the principal coefficients in $\Phi^*L_2=L_1(a\,\cdot)$ proves the first identity in \eqref{linid}. The second follows from Dirichlet uniqueness for $L_1$ since $a(v_2^h\circ\Phi)$ has trace $h$.

		To prove smooth dependence on $f$, use $a=\kappa^2$ to write
		\[
		\Phi^*\gamma_2=a^{2/(n-2)}\gamma_1,\quad
		d\log a=2(\Phi^*\beta_2-\beta_1).
		\]
		For a one-form $\theta$ put $C_\gamma(\theta)(V,W)=\theta(V)W+\theta(W)V-\gamma(V,W)\theta^{\sharp_\gamma}$. The conformal invariance of $C_\gamma(\theta)$ and the formula $\nabla^{e^{2\varphi}\gamma}=\nabla^\gamma+C_\gamma(d\varphi)$ for Levi-Civita connections give
		\[
		\Phi^*\widehat\nabla_2=\widehat\nabla_1,\quad
		\widehat\nabla_j=\nabla^{\gamma_j}-\frac{2}{n-2}C_{\gamma_j}(\beta_j).
		\]
		On $\Gamma$, $d\Phi$ fixes tangent vectors and maps the inward $\gamma_1$-unit normal to the inward $\gamma_2$-unit normal. Along a path $\gamma$ starting on $\Gamma$ with velocity $V$, the equations $(\Phi\circ\gamma)^\prime=d\Phi(V)$ and $\widehat\nabla_V(d\Phi)=0$ determine $\Phi$ and $d\Phi$ from the initial data on $\Gamma$, where $\widehat\nabla$ is the connection induced by $\widehat\nabla_1$ and $\widehat\nabla_2$. The connections and initial data depend smoothly on the parameters. Appending a short segment with variable endpoint to a fixed path gives smooth dependence of $\Phi$ up to $\partial M$. Equation \eqref{linid} determines $a$. At $f=0$ the connections and initial frames coincide, giving $(\Id,1)$. Uniqueness follows from the next lemma.
	\end{proof}

	\subsection{Dependence on the value of the solution}\label{sec:depend}

	We first extend Lemma~\ref{lem:jets} to the linearized equations.

	\begin{lemma}\label{jets}
		Fix $j\in\{1,2\}$ and a sufficiently small datum $f$. At $x\in M^\circ$ the jets $j_x^2v_j^h$ range over all two-jets satisfying $(L_jv)(x)=0$ as $h$ varies in $C_c^\infty(\Gamma)$. The values of $v_j^h$ at two distinct interior points can be prescribed independently. At $x\in\Gamma$ the pairs $(v_j^h(x),dv_j^h(x))$ fill $\R\oplus T_x^*M$.
	\end{lemma}
	\begin{proof}
		Apply the proof of Lemma~\ref{lem:jets} to $L_j/dV_g$, enlarging $M$ across $x$ when $x\in\Gamma$. In \eqref{dens}, smooth extensions keep $S+\Xi$ and $B$ uniformly close to $g^{-1}$ and zero in a sufficiently thin collar. Extension by zero to a fixed larger domain gives a uniform Poincar\'e constant for functions of zero trace, so smallness of $B$ gives coercivity.
	\end{proof}

	By Lemma~\ref{jets}, the functionals $h\mapsto v_2^h(y)$ at distinct interior points are nonzero and pairwise nonproportional. For $x\in M^\circ$, \eqref{linid} determines $\Phi_f(x)$ by proportionality and $a_f(x)$ by any $h$ with $v_1^h(x)\ne0$, proving uniqueness in Lemma~\ref{lin}.

	Fix $j$, $f\in\cU_\epsilon$ and $x\in\MG$. Choose directions $h_1,\ldots,h_{n+1}$ with linearly independent one-jets $j_x^1v_j^{h_i}$ and put $f_\tau=f+\sum_i\tau_i h_i$. The map $(y,\tau)\mapsto(y,u_{j,f_\tau}(y),du_{j,f_\tau}(y))$ is locally invertible at $(x,0)$, also in boundary charts. The inverse gives smooth local choices of data on $\cA_j(\epsilon)$ and, with the covector components fixed, on $\cP_j(\epsilon)$.

	Assume the local DN maps agree near zero. Fix $f$ as in Lemma~\ref{lin} and $h,k\in C_c^\infty(\Gamma)$. Write $a=a_f$, $\Phi=\Phi_f$ and put
	\begin{equation}\label{X}
		X_h=(d\Phi)^{-1}\partial_h\Phi,\quad
		r_h=\partial_h\log a-d\log a(X_h).
	\end{equation}
	Differentiating $v_2^k\circ\Phi=a^{-1}v_1^k$ in the direction $h$ gives
	\[
	a(\partial_h v_2^k)\circ\Phi=\partial_h v_1^k-dv_1^k(X_h)-r_hv_1^k.
	\]
	Since the mixed second derivatives of the two solution maps commute,
	\begin{equation}\label{reciprocity}
		dv_1^k(X_h)+r_h v_1^k=dv_1^h(X_k)+r_k v_1^h.
	\end{equation}
	If $j_x^1v_1^h=0$, the right hand side vanishes for all $k$. Since $j_x^1v_1^k$ is arbitrary by Lemma~\ref{jets}, $r_h(x)=0$ and $X_h(x)=0$. At each $x\in\MG$ the induced linear map $(v_1^h,dv_1^h)\mapsto(r_h,X_h)$ is symmetric by \eqref{reciprocity}. In particular,
	\begin{equation}\label{P}
		X_h=Y_f v_1^h+\mathsf P_f dv_1^h,\quad \mathsf P_f=\mathsf P_f^t.
	\end{equation}
	Local bases of one-jets give a smooth vector field $Y_f$ and a smooth bundle map $\mathsf P_f:T^*\MG\to T\MG$.

	To eliminate $\mathsf P_f$, fix $x\in M^\circ$ and choose $j_x^1v_1^h=0$. Then $X_h(x)=0$, $r_h(x)=0$, $\partial_h a(x)=0$ and $j_{\Phi(x)}^1v_2^h=0$ by \eqref{reciprocity}, \eqref{X} and \eqref{linid}. Since $\partial_h\Phi(x)=0$, the variations of $\Sden_2(\Phi(x))$ and $\Sden_1(x)$ vanish. Put $D=d\Phi(x)$ and $A=dX_h(x)$. From $\partial_h\Phi=d\Phi\,X_h$ we get $\partial_h D=DA$, $\partial_h\log|\det D|=\tr A$ and $\partial_hD^{-1}=-AD^{-1}$. Differentiating $|\det D|D^{-1}\Sden_2(\Phi(x))D^{-t}=a(x)\Sden_1(x)$ and dividing by $a(x)$ gives
	\[
	(\tr A)\Sden_1(x)-A\Sden_1(x)-\Sden_1(x)A^t=0.
	\]
	By \eqref{P}, $A=\mathsf P_f Q$, where $Q=(\partial_i\partial_jv_1^h)(x)$. In coordinates orthonormal for $\gamma_1$ at $x$, we have $\Sden_1(x)=\Id$ and $A^t=Q\mathsf P_f$, so
	\begin{equation}\label{algebra}
		\tr(\mathsf P_f Q)\Id-\mathsf P_f Q-Q\mathsf P_f=0.
	\end{equation}
	Since $j_x^1v_1^h=0$, the condition $(L_1v_1^h)(x)=0$ reduces to $\tr Q=0$ in these coordinates. By Lemma~\ref{jets} every trace-free symmetric $Q$ occurs. Taking the trace in \eqref{algebra} gives $(n-2)\tr(\mathsf P_f Q)=0$ for all such $Q$. Since $n\ge3$, $\mathsf P_f$ is a scalar matrix. Substitution of any nonzero $Q$ gives $\mathsf P_f=0$, also on $\Gamma$ by continuity. Equations \eqref{P} and \eqref{linid} give
	\begin{equation}\label{factor}
		\partial_h\Phi_f=d\Phi_f(Y_f)v_1^h,\quad
		\partial_h(u_{2,f}\circ\Phi_f)=(a_f^{-1}+d(u_{2,f}\circ\Phi_f)(Y_f))v_1^h.
	\end{equation}

	\para{Data giving the same value at $x$} By \eqref{factor}, $\Phi_f(x)$ and $u_{2,f}(\Phi_f(x))$ are constant along smooth paths in finite-dimensional families with $u_{1,f}(x)=s$. Let $w$ be the harmonic extension of a nonzero $h_*\in C_c^\infty(\Gamma)$, $h_*\ge0$. Positivity and the boundary point lemma give $w\ge c d_g(\cdot,\partial M)$. Since $v_j^{h_*}-w$ has zero trace and tends to zero in $C^1$ as $f\to0$, shrinking the data ball gives $v_j^{h_*}\ge c d_g(\cdot,\partial M)/2$ for $j=1,2$.

	Let $u_{1,f_0}(x)=u_{1,f_1}(x)=s$, with $f_i\in\cU_\delta$, and put $f_\theta=(1-\theta)f_0+\theta f_1$ for $0\le\theta\le1$. Taylor's formula for the solution map at $f=0$ gives
	\[
	\|u_{1,f_\theta}-(1-\theta)u_{1,f_0}-\theta u_{1,f_1}\|_{C^1(M)}\le C\delta^2.
	\]
	The difference has zero trace, so $|u_{1,f_\theta}(x)-s|\le C\delta^2d_g(x,\partial M)$. For $x\in\Gamma$ the segment already gives the required path. For $x\in M^\circ$ choose $\delta$ small enough that $4C\delta\|h_*\|_{C^{2,\alpha}}<c$. Then $f_\theta+\tau h_*\in\cU_{2\delta}$ for $|\tau|\le4C\delta^2/c$. On this interval $\partial_\tau u_{1,f_\theta+\tau h_*}(x)\ge cd_g(x,\partial M)/2$, so the endpoint values lie on opposite sides of $s$. The unique root $\tau(\theta)$ of $u_{1,f_\theta+\tau h_*}(x)=s$ is smooth and vanishes at $\theta=0,1$. The constants $C,c$ can be chosen for both equations.

	Choose $\epsilon>0$ so that the estimates and equality of the DN maps hold on $\cU_{4\epsilon}$ and the path construction applies for $\delta\le2\epsilon$. With $\delta=2\epsilon$, constancy along the corrected paths in $\cU_{4\epsilon}$ gives well-defined functions on $\cP_1(2\epsilon)$ by
	\begin{equation}\label{defFT}
		F(x,s)=\Phi_f(x),\quad T(x,s)=u_{2,f}(\Phi_f(x)),\quad u_{1,f}(x)=s,\quad f\in\cU_{2\epsilon}.
	\end{equation}
	Smoothness follows from the local choices of data after Lemma~\ref{jets}. Interchanging $J_1,J_2$ gives $(\Phi_f^{-1},1/(a_f\circ\Phi_f^{-1}))$ in \eqref{linid} by uniqueness. Using the same $f$ in both directions shows that $(F,T)$ maps $\cP_1(\delta)$ diffeomorphically onto $\cP_2(\delta)$ for every $0<\delta\le2\epsilon$. By \eqref{defFT} with $f=0$, $(F,T)$ fixes the zero section. For $x\in\Gamma$, we have $\Phi_f(x)=x$ and $u_{1,f}(x)=u_{2,f}(x)=f(x)$, so $(F,T)(x,s)=(x,s)$. The extensions required for admissibility are $\Phi_f$ from Lemma~\ref{lin} and $u_{2,f}$.

	\subsection{The affine ambiguity and determination near the zero section}\label{sec:attain}
	\para{Proof of Theorem~\ref{attain}} Fix $f\in\cU_{2\epsilon}$ and $(s,p)=(u_{1,f}(x),du_{1,f}(x))$. Differentiating \eqref{defFT} in $x$ gives $q=du_{2,f}(\Phi_f(x))$ by \eqref{DT}. Differentiation in $h$ gives $v_2^h\circ\Phi_f+q(\dot F)v_1^h=\dot T v_1^h$. Choosing $v_1^h(x)\ne0$ by Lemma~\ref{jets} yields $\lambda=\dot T-q(\dot F)=1/a_f>0$ by \eqref{linid}.

	At the same point, the first identity in \eqref{linid} reads $\omega D^{-1}S_{J_2}(F,T,q)D^{-t}=a_f S_{J_1}(x,s,p)$. Since $\lambda a_f=1$ and the first two terms in \eqref{fluxder} form a skew-symmetric map, $\sympart D_p J_2^{F,T}=S_{J_1}$. The difference $J_*=J_2^{F,T}-J_1$ satisfies $\partial_{p_i}J_*^j+\partial_{p_j}J_*^i=0$ on $\cA_1(2\epsilon)$. Applying \eqref{eq:secondZ} in the $p$ variables gives $D_p^2 J_*=0$.

	On each fiber, $D_pJ_*$ and $J_*-(D_pJ_*)p$ are locally constant. The corrected path with $\delta=\epsilon$ joins any two differentials in a fiber of $\cA_1(\epsilon)$ within the corresponding fiber of $\cA_1(2\epsilon)$. The endpoint values agree, defining $K$ and $H_0$ on $\cP_1(\epsilon)$, smooth by local choice of data. At $f=0$, \eqref{defFT} and \eqref{linid} give $F_0=\Id$, $T(x,0)=0$ and $\lambda=1$. Evaluating $J_*$ and \eqref{fluxder} at $(s,p)=(0,0)$ yields $H_0(x,0)=0$ and $K(x,0)=0$.

	For $f\in\cU_\epsilon$ put $u=u_{1,f}$. Changing variables by $y=\Phi_f(x)$ as in \eqref{eq:change} pulls the flux of $u_{2,f}$ back to $J_2^{F,T}(x,u,du)$. By \eqref{affine} the difference of the weak equations gives $\Div_g(H_0(x,u)+K(x,u)du)=0$ in $M^\circ$. Composition with $\Phi_f$ preserves traces supported in $\Gamma$, so equality of the DN maps gives $\nu^\flat(H_0(x,u)+K(x,u)du)=0$ on $\Gamma$. At $(s,p)=(u(x),du(x))$ the divergence identity reads
	\[
	\Div_x H_0(x,s)+p(\partial_s H_0(x,s)+\Div_x K(x,s))=0.
	\]
	The fiber over each $(x,s)$ is open. Separating the constant and linear terms in $p$ in the interior and boundary identities gives \eqref{null}.

	\para{Sufficiency and uniqueness} Conversely, assume \eqref{affine} for an admissible $(F,T)$ with $H_0,K$ as in Theorem~\ref{attain}. For $f\in\cU_\epsilon$ put $u=u_{1,f}$. Since $d\widetilde u_f\circ\Phi_f=q$, the field $H_0(x,u)+K(x,u)du$ extends to $M$ as the difference of the two fluxes in \eqref{affine}. By \eqref{null} the difference is divergence free in $M^\circ$ with zero normal flux on $\Gamma$. Changing variables shows that $\widetilde u_f$ solves \eqref{pde} for $J_2$. Admissibility and uniqueness imply $\widetilde u_f=u_{2,f}$, proving \eqref{match}. Tests with traces supported in $\Gamma$ give equality of the local DN maps on $\cU_\epsilon$.

	Differentiating \eqref{match} gives $v_2^h(\Phi_f(x))=\lambda v_1^h(x)$ for all $h$. At each interior point proportionality of the nonzero functionals determines $\Phi_f(x)$ by Lemma~\ref{jets}. Varying $f$ gives $F$ and then $T$ by \eqref{match}. Over $\Gamma$ both maps are prescribed. Openness of the fibers gives uniqueness of $H_0,K$ in \eqref{affine}.

	\para{Proof of Theorem~\ref{germ}} Fix $s$ and a connected relatively open $O\subset\MG$ meeting $\Gamma$ such that $(x,s,0)\in\cA_1(\epsilon)$ for all $x\in O$. At $p=0$ attainability gives invertibility of $D=E$ and smallness of $q=E^{-t}d_xT$, with $\omega=\rho$. By \eqref{normal} and \eqref{affine},
	\begin{align}
		H_0&=\rho E^{-1}J_2(F,T,E^{-t}d_xT)=\bar A_s d_x(T-s),\notag\\
		\bar A_s&=\rho E^{-1}\left(\int_0^1 D_pJ_2(F,T,\theta E^{-t}d_xT)\,d\theta\right)E^{-t}.\label{ell}
	\end{align}
	The symmetric part of $\bar A_s$ is positive definite. By \eqref{null}, $w=T(\cdot,s)-s$ satisfies
	\[
	\begin{cases}
		\Div_g(\bar A_s dw)=0 & \text{in }O^\circ,\\
		w=0 & \text{on }O\cap\Gamma,\\
		\nu^\flat(\bar A_s dw)=0 & \text{on }O\cap\Gamma.
	\end{cases}
	\]
	Extend $\bar A_s$ and $g$ smoothly across a smaller patch. The zero trace and conormal derivative make the zero extension of $w$ a weak solution. Unique continuation gives $T=s$ and $H_0=0$ on $O$.

	Each compact $B\subset\MG$ lies in a connected relatively open $O$ meeting $\Gamma$ with $\overline O\subset\MG$. To see this, cover $B$ by finitely many relatively compact coordinate balls or half-balls in $\MG$ and join them to a half-ball at $\Gamma$ by narrow neighborhoods of interior paths. Compactness of $\overline O$ and openness of $\cA_1(\epsilon)$ give attainability throughout $O$ for $|s|+|p|_g$ small. We obtain \eqref{simple} near the zero section over $B$. Differentiating in $p$ at zero yields
	\begin{equation}\label{linear}
		K=\rho E^{-1}D_pJ_2(F,s,0)E^{-t}-D_pJ_1(x,s,0).
	\end{equation}
	Symmetry of both derivatives forces $K=0$ by \eqref{linear}. For $\Gamma=\partial M$ take $B=M$. In this case \eqref{simple} also suffices. For small $s$ and $f$, the maps $F_s$ and $\Phi_f(x)=F(x,u_{1,f}(x))$ fix $\partial M$ and are diffeomorphisms by $C^1$ closeness to the identity. Since $u_{1,f}\circ\Phi_f^{-1}$ has small $C^{2,\alpha}$ norm and trace $f$, \eqref{eq:skew} and the change of variables in \eqref{eq:change} give equality of the DN maps.

	\para{A common extension of the change of coordinates} The interval of definition of $F(x,\cdot)$ may shrink near the unobserved boundary. By \eqref{simple} and \eqref{eq:sympull}, \eqref{eq:recF} holds near $s=0$ over $\MG$. The recursion following \eqref{eq:recF}, starting with $F_0=\Id$, extends all Taylor coefficients of $F$ smoothly to $M$. Equation \eqref{linear} gives the same conclusion for $K$.

	On a closed extension of $M$ with a smooth metric write $\mathcal V(x,s)=\exp_x^{-1}F(x,s)$ near $s=0$ over $\MG$. Put $\mathcal V_k=\partial_s^k\mathcal V(\cdot,0)$ on $M$. Choose $\chi_*\in C_c^\infty((-1,1))$ equal to $1$ near $0$ and a locally finite smooth partition of unity $\{\psi_\ell\}_{\ell\in\N}$ on $\MG$ with compact supports in $\MG$. Set
	\[
	\mathcal V_*=\sum_{k\ge1}\chi_*(s/\delta_k)\frac{s^k}{k!}\mathcal V_k,\quad
	\widehat{\mathcal V}=\mathcal V_*+\sum_{\ell\ge1}\psi_\ell(x)\chi_*(s/\eta_\ell)(\mathcal V-\mathcal V_*).
	\]
	Choose $\delta_k>0$ so that the $k$th term has $C^{k-1}$ norm at most $2^{-k}$, possible since the norm is $O_k(\delta_k)$. The sum $\mathcal V_*$ is smooth and has the prescribed Taylor coefficients. On $\supp\psi_\ell$, $\mathcal V-\mathcal V_*$ vanishes to infinite order at $s=0$. Choose $\eta_\ell>0$ small enough that the $\ell$th correction is supported in the domain of $\mathcal V$ and has $C^\ell$ norm at most $2^{-\ell}$ after extension by zero. Both sums converge smoothly up to $\partial M$ and vanish on $\Gamma$. Local finiteness gives $\widehat{\mathcal V}=\mathcal V$ near $s=0$ over $\MG$. Extend $\widehat{\mathcal V}$ smoothly to the closed manifold and subtract the value of the extension at $s=0$. For small $s$ the maps $\widehat F_s(x)=\exp_x\widehat{\mathcal V}(x,s)$ are diffeomorphisms by $C^1$ closeness to the identity and agree with $F$ near the zero section over $\MG$.

	\subsection{Analyticity in \texorpdfstring{$p$}{p} and symmetry of \texorpdfstring{$D_pJ$}{the derivative in p}}
	To extend \eqref{affine} analytically in $p$ to a fixed ball over $\cP_1(\epsilon)$, we need uniform bounds on $D(p)^{-1}$ and $q(p)$.

	\begin{corollary}\label{cor:analyticp}
		Under the hypotheses of Theorem~\ref{germ}, suppose $J_j(x,s,\cdot)$ are real analytic for $|p|_g<r$ with a common $r>0$ for all $x$ and small $s$. Let $F,T,H_0,K$ be as in Theorem~\ref{attain}. There exist $r_0,\epsilon_*>0$ such that for every $0<\epsilon\le\epsilon_*$,
		\[
			T(x,s)=s,\quad H_0(x,s)=0,\quad J_2^F(x,s,p)=J_1(x,s,p)+K(x,s)p
		\]
		for all $(x,s)\in\cP_1(\epsilon)$ and $|p|_g<r_0$. If $D_pJ_j(x,s,0)$ are symmetric for small $s$, then $K=0$ on $\cP_1(\epsilon)$.
	\end{corollary}

	\begin{proof}
		Choose $0<r_1<r$ in the ellipticity region for small $|s|$ and take $\epsilon$ small enough that $|du_{j,f}|_g<r_1$. Fix $s$ and put $\Omega_s=\{x:(x,s)\in\cP_1(\epsilon)\}$. Every component of $\Omega_s$ meets $\Gamma$. For $s>0$ and $x\in\Omega_s\cap M^\circ$, Lemma~\ref{jets} gives a perturbation with $u(x)>s$, where $u=u_{1,f}$. Let $U$ be the component of $\{z\in M:u(z)>s\}$ containing $x$. Since $u=s$ on the relative boundary of $U$, the maximum principle with coefficient $\int_0^1D_pJ_1(\cdot,u,\theta du)\,d\theta$ gives a maximum of $u$ on $\overline U$ at a point of $U\cap\partial M$, necessarily in $\Gamma$. For each $z\in U$, continuity of $\tau\mapsto u_{1,\tau f}(z)$ on $[0,1]$ gives $z\in\Omega_s$. Use a minimum for $s<0$, while $\Omega_0=\MG$.

		We next bound $D=d\Phi_f$, $D^{-1}$ and $\lambda=1/a_f$ uniformly in $f\in\cU_\epsilon$. In Lemma~\ref{lin}, $\gamma_j$ are uniformly comparable to $g$ and $|\beta_j|_g\le C\epsilon$. Indeed, $B=\partial_sJ$ vanishes at $(s,p)=(0,0)$ by \eqref{normal}, and $\Xi(x,0,0)=0$ gives $\|\Xi(\cdot,u_f,du_f)\|_{C^1}\le C\epsilon$ by the $C^{2,\alpha}$ estimate. Put $b=a_f^{-1/(n-2)}$. Since $\Phi_f^*\gamma_2=b^{-2}\gamma_1$, we have $|D|\le C/b$ and $|D^{-1}|\le Cb$. The identity $d\log a_f=2(\Phi_f^*\beta_2-\beta_1)$ gives $|db|\le C\epsilon(1+b)$. Integrating $d\log(1+b)$ along paths of uniformly bounded length from $\Gamma$, where $b=1$, gives $b=1+O(\epsilon)$.

		Fix $(x,s,p)\in\cA_1(\epsilon)$. Evaluate $S_1=S_{J_1}$ at $(x,s,p)$ and $S_2=S_{J_2}$ at $(F,T,q)$. By \eqref{affine} and \eqref{fluxder}, $S_1=\omega\lambda D^{-1}S_2D^{-t}$. Adding $p_i$ times the last column of $d(F,T)$ to column $i$ for $1\le i\le n$ gives the block determinant identity $\det d(F,T)=\lambda\det D$ by \eqref{DT}. Since $\lambda>0$, $\omega\lambda=\mu(F)|\det d(F,T)|/\mu(x)$ is independent of $p$. Logarithmic differentiation of the determinant of $S_1$ in the direction $\delta p=\xi$ on the open fiber gives
		\[
			2\xi(V_p)=\tr(S_2^{-1}D_p S_2[\lambda D^{-t}\xi])-\tr(S_1^{-1}D_p S_1[\xi]),
		\]
		since $\delta q=\lambda D^{-t}\xi$ and $\delta\log|\det D|=\xi(V_p)$.
		Taking the supremum over $|\xi|_g=1$ and using the uniform bounds for $S_j^{-1}$ and $D_pS_j$ yields $|V_p|,|D^{-1}|,\lambda\le C$. Also $|p|_g+|q|_g\le C_0\epsilon$ by the solution estimates. Both $C\ge1$ and $C_0$ are independent of $(x,s,p)$ and $\epsilon$.

		For $p'\in T_x^*M$, \eqref{DT} gives
		\[
			D(p')=D(p)(\Id+V_p\otimes(p'-p)),\quad q(p')=q(p)+\lambda D(p')^{-t}(p'-p),
		\]
		where the second identity holds whenever $D(p')$ is invertible. Choose $r_0>0$ so that $2Cr_0<1/2$ and $4C^2r_0<r_1/2$, and then $\epsilon_*>0$ small enough that $C_0\epsilon_*<\min\{r_0,r_1/2\}$. For $|p'|_g<r_0$ we have $|V_p||p'-p|_g\le 2Cr_0<1/2$. The first identity gives $|D(p')^{-1}|\le2C$, and the second gives $|q(p')|_g\le C_0\epsilon+4C^2r_0<r_1$. Since $p$ belongs to this ball and the fiber is open, real analyticity extends \eqref{affine} to the ball.

		At $p'=0$ we obtain \eqref{ell} throughout $\Omega_s$. The boundary values $T=s$ and $\nu^\flat H_0=0$ on $\Gamma\cap\Omega_s$ give $T=s$ and $H_0=0$ on each component by the unique continuation argument following \eqref{ell}. Since $D(p')$ is invertible throughout the ball, $1+p'(V_0)=\det D(p')/\det D(0)>0$. Equation \eqref{affine} reduces to \eqref{simple}. If both $D_pJ_j(x,s,0)$ are symmetric, \eqref{linear} gives $K=0$.
	\end{proof}

	For symmetric $D_pJ_j$, the skew part of \eqref{fluxder} determines $\dot F$.

	\begin{corollary}\label{var}
		Under the hypotheses of Theorem~\ref{germ}, suppose $D_pJ_j(x,s,p)$ are symmetric near the zero section. The transformation of Theorem~\ref{attain} satisfies $F(x,s)=x$, $K=0$ and $H_0=0$ on $\cP_1(\epsilon)$ for all sufficiently small $\epsilon$. In particular, $J_1=J_2$ near the zero section over $\MG$. Under the additional analyticity assumption of Corollary~\ref{cor:analyticp}, $J_1(x,s,p)=J_2(x,s,p)$ for all $(x,s)\in\cP_1(\epsilon)$ and $|p|_g<r$. With real analyticity in $(s,p)$ on a common connected ball, $J_1=J_2$ on the ball for every $x\in M$.
	\end{corollary}
	\begin{proof}
		At an attainable state, write $W=J_2^{F,T}=J_1+H_0+Kp$. Taking skew parts in \eqref{fluxder} gives
		\[
		K=W\otimes V_p-V_p\otimes W,\quad V_p=D^{-1}\dot F.
		\]
		Choose a nonzero covector $\xi$ with $\xi(V_p)=0$. For small $\tau$, $p+\tau\xi$ is attainable and $V_{p+\tau\xi}=V_p$ since $D(p+\tau\xi)V_p=\dot F$. Differentiating $K\xi=-\xi(W)V_p$ along $p+\tau\xi$ gives $0=-\xi(D_pJ_1[\xi])V_p$ by skew symmetry of $K$. Ellipticity forces $V_p=0$, so $\dot F=0$ and $K=0$. At fixed $x$, the attainable values of the solution form an interval containing zero by connectedness of the data ball. The initial conditions $F_0=\Id$, $H_0(x,0)=0$ and the identity $\partial_sH_0=-\Div_xK=0$ give $F(x,s)=x$ and $H_0=0$. By the proof of Theorem~\ref{germ}, the same $T$ satisfies $T(x,s)=s$ near the zero section over $\MG$, so \eqref{affine} gives $J_1=J_2$ there. Under the assumptions of Corollary~\ref{cor:analyticp}, equality for $|p|_g<r_0$ extends to $|p|_g<r$ by real analyticity at fixed $(x,s)$. Joint analyticity gives equality on the ball by the identity theorem at each interior point and continuity up to $\partial M$.
	\end{proof}

	\begin{corollary}\label{cor:independent}
		Under the hypotheses of Theorem~\ref{germ}, independence of $J_j$ from $s$ implies $J_1=J_2$ near $p=0$ over $\MG$.
	\end{corollary}
	\begin{proof}
		Since $D_pJ_j(x,s,0)=g^{-1}$, the skew and symmetric parts of \eqref{linear} give $K=0$ and $F_s^*(g^{-1}dV_g)=g^{-1}dV_g$ near the zero section. For $n\ge3$ the second identity implies $F_s^*g=g$. For small $|s|$, $F_s$ fixes a boundary patch of each connected neighborhood used in the proof of Theorem~\ref{germ}. The path argument in the proof of Lemma~\ref{lin} gives $F_s=\Id$, and \eqref{simple} yields $J_1=J_2$.
	\end{proof}

	\section{Sharp bounds for the attainable set}\label{sec:size}

	In boundary normal coordinates $x=(y,t)$, $t=d_g(x,\partial M)$, write $g=dt^2+h_t$ and $p=p_t\,dt+p'$, with $p_t=p(\partial_t)$ and $p'$ tangential, $|p'|_{h_t}^2=h_t^{-1}(p',p')$. Over a compact subset of $\partial M\setminus\overline\Gamma$ the zero trace gives $u_f=O(\epsilon t)$ for $f\in\cU_\epsilon$. To apply \eqref{ell} we need $(u_f,du_f)=(s,0)$. The condition $\partial_tu_f(x)=0$ alone implies $u_f(x)=O(\epsilon t^3)$.

	\begin{theorem}\label{thm:size}
		There exist $c,\delta_0,\epsilon_*>0$ such that for $0<\epsilon\le\epsilon_*$, $y\in\partial M$ and $0<t<\delta_0$, the sets $\cA_j(\epsilon)$, $j=1,2$, contain all $(x,s,p)$ satisfying
		\begin{equation}\label{eq:box}
			|s|<c\epsilon t^3,\quad |p_t|<c\epsilon t^2,\quad |p'|_{h_t}<c\epsilon t.
		\end{equation}
		For each compact $B\subset\partial M\setminus\overline\Gamma$, every $(x,s,p)\in\cA_j(\epsilon)$ with $y\in B$, $0<t<\delta_0$ and $p_t=0$ satisfies $|s|\le C_B\epsilon t^3$, with $C_B$ independent of $\epsilon,t$ and $j$.

		If the local DN maps agree near $f=0$, then, after decreasing $\epsilon_*$, the transformation in Theorem~\ref{attain} satisfies
		\[
		T(x,s)=s,\quad H_0(x,s)=0\quad\text{for }0<t<\delta_0,\quad |s|<c\epsilon t^3.
		\]
		In this range \eqref{simple} holds for every $p$ with $(x,s,p)\in\cA_1(\epsilon)$.
	\end{theorem}

	The three exponents in \eqref{eq:box} are sharp for boxes centered at zero over $\partial M\setminus\overline\Gamma$. Real analyticity in $p$ gives \eqref{simple} for $|s|<c\epsilon t$, $|p|_g<r_0$ by Corollary~\ref{cor:linear-range}. Section~\ref{sec:sharp} proves optimality of the cubic range for variational $J_j$ and rules out a uniform neighborhood in \eqref{simple} even for $J_j$ real analytic in $(s,p)$.

	\subsection{Boundary jets and the cubic range of solution values}
	Fix $y_0\in\partial M$ and a nonempty open set $\Gamma_*\Subset\Gamma$ with $y_0\notin\overline{\Gamma_*}$.

	\begin{lemma}\label{lem:normaljet}
		For $k\in\N\cup\{0\}$, one can prescribe the tangential $k$-jet of $\partial_tv|_{t=0}$ at $y_0$ by choosing $v\in\cH_{\Gamma_*}$.
	\end{lemma}
	\begin{proof}
		Apply the proof of Lemma~\ref{lem:jets} with $\Gamma_0\Subset\Gamma_*$ and no interior points.
	\end{proof}

	\begin{proof}[Proof of Theorem~\ref{thm:size}]
		Fix $j\in\{1,2\}$ and write $J=J_j$, $u=u_{j,f}$ for small $f\in C_c^\infty(\Gamma_*)$. Near $y_0$ the trace vanishes. For $\psi=\partial_tu|_{t=0}$ the equation gives
		\begin{equation}\label{eq:normalB}
			\partial_t^2u|_{t=0}=\psi\,\mathscr F(y,\psi,d_y\psi)
		\end{equation}
		for some smooth $\mathscr F$. Indeed, the coefficient of $\partial_t^2u$ is positive and all tangential derivatives of the trace vanish. At $\psi=0$, \eqref{normal} gives zero mixed coefficients in boundary normal coordinates and zero lower order terms. Solving for $\partial_t^2u$ gives a smooth function vanishing at $\psi=0$ for every $d_y\psi$, proving \eqref{eq:normalB}.

		We prescribe $\psi,d_y\psi$ and $r=\partial_t^3u|_{t=0}$ independently near zero at $y_0$. Write $\Delta_g=\partial_t^2+\mathfrak h\partial_t+\Delta_{h_t}$ with $\mathfrak h=\partial_t\log\sqrt{\det h_t}$. For $v\in\cH_{\Gamma_*}$ put $\phi=\partial_tv|_{t=0}$. Since $v(y,0)=0$ near $y_0$, $\partial_t^2v|_{t=0}=-\mathfrak h|_{t=0}\phi$. Differentiating $\Delta_g v=0$ in $t$ gives
		\[
		\partial_t^3v|_{t=0}=-\Delta_{h_0}\phi+
		(\mathfrak h^2-\partial_t\mathfrak h)|_{t=0}\phi.
		\]
		Lemma~\ref{lem:normaljet} allows independent choices of $\phi,d_y\phi,\Delta_{h_0}\phi$ at $y_0$. Since $v$ is a first variation at zero, $f\mapsto(\psi,d_y\psi,r)|_{y=y_0}$ has invertible differential at zero on some $(n+1)$-dimensional subspace of $C_c^\infty(\Gamma_*)$. Restrict $f$ to this subspace. Taylor's formula and \eqref{eq:normalB} give
		\[
			u/t=\psi(1+t\mathscr F/2)+t^2U,\quad \partial_tu=\psi(1+t\mathscr F)+t^2V
		\]
		with $U,V$ smooth in $(y,t,f)$ and $U|_{t=0}=r/6$, $V|_{t=0}=r/2$. To impose $\psi=t^2a$ we introduce $a\in\R$ and consider
		\[
			(f,a)\longmapsto(\psi-t^2a,\ a(1+t\mathscr F/2)+U,\ d_yu/t,\ a(1+t\mathscr F)+V).
		\]
		Here $d_yu$ is taken at fixed $f$. At $t=0$ the map is $(\psi,a+r/6,d_y\psi,a+r/2)$ and the $(a,r)$ block has determinant $1/3$. The inverse function theorem with parameters $(y,t)$ gives a smooth local inverse near $(y_0,0)$ sending zero to zero. For the target $(0,s/t^3,p'/t,p_t/t^2)$ the first equation gives $\psi=t^2a$ and the remaining equations give $(u,du)=(s,p)$. The inverse satisfies
		\[
			\|f\|_{C^{2,\alpha}}\le C(|s|/t^3+|p'|_{h_t}/t+|p_t|/t^2).
		\]
		A finite cover of $\partial M$ makes $C$ and the radius uniform for $j=1,2$. Choose $3Cc<1$ and $\epsilon_*$ small enough that the scaled targets lie within this radius. Then $\|f\|_{C^{2,\alpha}}<\epsilon$.

		For the upper bounds take $f\in\cU_\epsilon$ and a compact $B\subset\partial M\setminus\overline\Gamma$. In nondivergence form the principal matrix $\sympart D_pJ(x,u,du)$ is uniformly bounded in $C^{1,\alpha}$. The lower order term vanishes at $(u,du)=(0,0)$ and has $C^{1,\alpha}$ norm $O(\epsilon)$ by the $C^{2,\alpha}$ bound for $u$. Local boundary Schauder estimates give $\|u\|_{C^3}\le C_B\epsilon$ in a collar over $B$. By \eqref{eq:normalB}, both $u/t$ and $\partial_tu$ equal $\psi+O_B(t|\psi|+\epsilon t^2)$. For small $t$ the first expansion gives $|\psi|\le 2|u|/t+C_B\epsilon t^2$. Subtracting the expansions yields
		\begin{equation}\label{eq:normalgap}
			|\partial_tu-u/t|\le C_B(|u|+\epsilon t^2).
		\end{equation}
		If $p_t=0$, then $(1-C_Bt)|s|\le C_B\epsilon t^3$, so $|s|\le 2C_B\epsilon t^3$ for $C_Bt\le1/2$. If $s=0$, then $|p_t|\le C_B\epsilon t^2$. The zero trace and the $C^2$ bound give $|p'|_{h_t}\le C_B\epsilon t$. Increasing $C_B$ for $t$ bounded away from zero extends the estimates to the whole collar. Restricting to each coordinate axis proves optimality.

		Suppose the local DN maps agree. Decrease $\delta_0$ so that \eqref{eq:box} holds up to $t=\delta_0$. The collar retraction shows that the compact set $\{d_g(\cdot,\partial M)\ge\delta_0\}$ is connected. Join the set to $\Gamma$ by a path in $\MG$. On the union, Lemma~\ref{jets} at $f=0$, the inverse function theorem and compactness give attainability for $|s|+|p|_g<c_0\epsilon$. Decrease $c$ so that $c\delta_0^3<c_0$. If $|s|<c\epsilon t^3$, then $(s,0)$ is attainable along the entire inward normal segment from $t$ to $\delta_0$ by \eqref{eq:box}. The component of $\{z:(z,s,0)\in\cA_1(\epsilon)\}$ containing $x$ meets $\Gamma$. The unique continuation argument following \eqref{ell} gives $T=s$ and $H_0=0$ on this component.

		Since the bound on $|s|$ is strict, $T=s$ near $(x,s)$. For every attainable $p$, \eqref{DT} gives $q=D^{-t}p$. From $E=D-\dot F\otimes p$ we obtain $\det E/\det D=1-q(\dot F)=\lambda>0$. In particular $E$ is invertible, $1+p(V_0)=1/\lambda$ and \eqref{affine} reduces to \eqref{simple}.
	\end{proof}

	\subsection{The linear range for nonlinearities analytic in \texorpdfstring{$p$}{p}}

	\begin{corollary}\label{cor:linear-range}
		Under the hypotheses of Corollary~\ref{cor:analyticp}, there exist $c,r_0,\epsilon_*>0$ such that for every $0<\epsilon\le\epsilon_*$ and $x\in M^\circ$,
		\begin{equation}\label{eq:linerange}
			J_2^F(x,s,p)=J_1(x,s,p)+K(x,s)p,\quad |s|<c\epsilon d_g(x,\partial M),\quad |p|_g<r_0,
		\end{equation}
		with $F,K$ as in Theorem~\ref{attain}. If $J_j$ are variational, then $J_1(x,s,p)=J_2(x,s,p)$ in the same range of $s$ for all $|p|_g<r$. For $\Gamma\ne\partial M$ the exponent $1$ is optimal even for $J_j(x,s,p)=A_j(x,s)p$ with symmetric $A_j$.
	\end{corollary}
	\begin{proof}
		For $h_*$ as in Section~\ref{sec:depend}, $\partial_\tau u_{1,\tau h_*}(x)\ge c_1d_g(x,\partial M)$ for $|\tau|\le\epsilon/(2\|h_*\|_{C^{2,\alpha}})$. Integration gives $(x,s)\in\cP_1(\epsilon)$ whenever $|s|<c\epsilon d_g(x,\partial M)$ and $0<c<c_1/(2\|h_*\|_{C^{2,\alpha}})$. One attainable differential at $(x,s)$ suffices by Corollary~\ref{cor:analyticp}. For variational $J_j$ apply Corollary~\ref{var}.

		Fix $x_0\in\partial M\setminus\Gamma$. Choose a smooth $\rho_0$ positive off $x_0$ and equal to $|y|^2+t^2$ in boundary normal coordinates centered there. Set $J_1=(1+\chi_+(s^2-\rho_0))p^\sharp$, $J_2=p^\sharp$, where $\chi_+(\tau)=e^{-1/\tau}$ for $\tau>0$ and zero otherwise. For $f\in\cU_\epsilon$ the harmonic extension $w_f$ vanishes at $x_0$, so $|w_f|\le C\|w_f\|_{C^1}\sqrt{\rho_0}\le C'\epsilon\sqrt{\rho_0}$. For small $\epsilon$ both fluxes along $w_f$ equal $\nabla_g w_f$, giving identical local DN maps by uniqueness. Yet $J_1\ne J_2$ at $(0,t)$ for $s=2t$ and $p\ne0$.

		Suppose \eqref{simple} holds for $|s|<\min\{s_0,c\epsilon d_g(x,\partial M)^\gamma\}$ and $p$ near zero, with $s_0>0$ and $\gamma<1$. Wherever $F_s(x)\in M^\circ$, the quadratic term in \eqref{eq:lineargraph} must vanish since $J_1+Kp$ is linear in $p$. Positive definiteness of $g_s^{-1}$ gives $V_0=0$ and $\dot F=0$. Starting from $F_0(x)=x$ for fixed $x\in M^\circ$, we obtain $F_s(x)=x$ throughout the interval by continuation. The strict inequality on $|s|$ then gives $d_xF=\Id$. For fixed $\epsilon$ and small $t$ we have $2t<c\epsilon t^\gamma$. Comparing symmetric linear terms at $s=2t$ gives a contradiction. Taking $\gamma=0$ rules out a uniform neighborhood.
	\end{proof}

	\subsection{Sharpness of the cubic range and failure of uniform determination}\label{sec:sharp}

	\para{A change in the value of the solution} We construct variational $J_1,J_2$ with identical local DN maps for which $T(x,s)\ne s$ at the attainable value $s=3t^3/2$.

	Let $M$ be a closed Euclidean ball, $\overline\Gamma\ne\partial M$ and $y_0\in\partial M\setminus\overline\Gamma$. Choose a smooth cutoff $\chi(y,t)$ supported in a thin collar away from $\overline\Gamma$ and equal to one near $(y_0,0)$. Let $\chi_1\in C^\infty_c((1,2))$ equal one near $3/2$ and $\chi_2\in C^\infty_c((1/4,4))$ equal one on $[1/2,3]$. For $t>0$ put
	\[
	\mathscr R(x,s)=\chi(y,t)e^{-1/t}\chi_1(s/t^3),\quad T(x,s)=s+\mathscr R(x,s),\quad \chi_3(x,p)=\chi_2(p_t/t^2).
	\]
	We require $J_1(x,u,du)=\nabla_g(T(\cdot,u))$ along small solutions. The term $(d_x\mathscr R)^\sharp$ would violate \eqref{normal} at $p=0$. The cutoff $\chi_3$ removes this term near $p=0$ while preserving the flux along solutions. Take $J_2=p^\sharp$ and $J_1=D_p\mathscr W$ with
	\begin{equation}\label{cutoff}
		\mathscr W=\tfrac12 |p|^2+\chi_3(\langle d_x\mathscr R,p\rangle+\tfrac12 \partial_s\mathscr R|p|^2)
		+(1-\chi_3)\mathscr R\,|p|^4/4.
	\end{equation}
	On bounded $(s,p)$ sets each derivative of $\mathscr R$ and $\mathscr W-|p|^2/2$ is bounded near $t=0$ by $Ct^{-N}e^{-1/t}$ for some $C>0$ and $N\in\N$. Both corrections extend smoothly by zero. In a sufficiently thin collar $\dot T>1/2$. Both $J_j$ satisfy \eqref{normal} and $D_pJ_j$ are symmetric positive definite for small $(s,p)$.

	Let $u=u_{1,f}$ with $f\in\cU_\epsilon$. If $t>0$ and $(x,u(x))\in\supp\mathscr R$, then $1\le u/t^3\le2$. Since $|u|\le C\epsilon t$ over $\supp\chi$, we have $t^2\le C\epsilon$. Dividing \eqref{eq:normalgap} by $t^2$ gives
	\[
	\left|\frac{\partial_tu}{t^2}-\frac{u}{t^3}\right|\le C(t+\epsilon)<\tfrac12
	\]
	for small $\epsilon$. In particular $1/2<\partial_tu/t^2<3$, so $\chi_3=1$ and $D_p\chi_3=0$. If $(x,u(x))\notin\supp\mathscr R$, all corrections vanish. Setting $v=T(\cdot,u)$ gives
	\[
	J_1(x,u,du)=(d_x\mathscr R+(1+\partial_s\mathscr R)du)^\sharp=(dv)^\sharp.
	\]
	The identity extends to $\partial M$ by smoothness, so $\Delta_gv=0$ with $v|_{\partial M}=f$ since $\mathscr R|_{\partial M}=0$. By uniqueness $v=u_{2,f}$ and the fluxes agree on $\Gamma$.

	Set $x_t=(y_0,t)$ and $s_t=3t^3/2$. For fixed small $\epsilon>0$, the bound $\partial_\tau u_{1,\tau h_*}(x_t)\ge c_1t$ in Section~\ref{sec:depend} gives $(x_t,s_t)\in\cP_1(\epsilon)$ for small $t$ since $s_t=o(\epsilon t)$. By Corollary~\ref{var}, $F(x,s)=x$. For any datum realizing $u(x_t)=s_t$, \eqref{match} gives $T(x_t,s_t)=v(x_t)=s_t+e^{-1/t}\ne s_t$. Since $\chi_1=1$ near $3/2$, $\partial_s\mathscr R(x_t,s_t)=0$. By openness of $\cA_1(\epsilon)$ and the choice of $\chi_3$, all $p$ near $du(x_t)$ are attainable at $(x_t,s_t)$ and satisfy
	\[
	J_1(x_t,s_t,p)=p^\sharp+(d_x\mathscr R(x_t,s_t))^\sharp,\quad
	d_x\mathscr R(x_t,s_t)=t^{-2}e^{-1/t}\,dt\ne0.
	\]
	For every $\gamma<3$ we have $s_t/(\epsilon t^\gamma)\to0$. The exponent $3$ for $T=s$ is optimal.

	No smooth ambient family $F$ with $F_0=\Id$ can give \eqref{simple} near $du(x_t)$ or near $p=0$ at $(x_t,s_t)$ for all small $t$. Indeed, $F_{s_t}(x_t)=x_t+O(t^3)\in M^\circ$. By \eqref{eq:lineargraph}, $(1+p(V_0))J_2^F$ is a polynomial of degree at most two in $p$ with zero constant term. Near $du(x_t)$ the polynomial representing $(1+p(V_0))(J_1+Kp)$ has nonzero constant term $(d_x\mathscr R)^\sharp$. The two polynomials cannot agree on an open set.

	For $|p|<t^2/4$, $\chi_3=0$ and the quartic term in \eqref{cutoff} gives $J_1(x_t,s_t,p)=p^\sharp+e^{-1/t}|p|^2p^\sharp$. Now $(1+p(V_0))(J_1+Kp)$ has nonzero cubic term $e^{-1/t}|p|^2p^\sharp$. For any $c_1>0$ and $\gamma<3$, the ball $|s|+|p|<c_1\epsilon t^\gamma$ contains $(s_t,p)$ for all small $t$ and $|p|<\min\{t^2/4,c_1\epsilon t^\gamma/2\}$. The cubic term precludes \eqref{simple} on the ball.

	\para{A counterexample on an annulus} Let $M=\{x=(x_1,z)\in\R\times\R^{n-1}:1\le |x|\le3\}$ with the Euclidean metric and $\Gamma=\{|x|=3\}$. A horizontal displacement can cross the hole for fixed $s$ but stays in a single horizontal interval of $M$ along a small solution. This rules out a uniform neighborhood in \eqref{simple} even for $J_j$ real analytic in $(s,p)$.

	Put $\delta=1-|z|^2$. On $M$ let $\sigma_*(x_1,z)=e^{-1/\delta}$ for $\delta>0$ and $x_1>0$, and zero otherwise. The function is constant on each horizontal interval. For $\delta>0$ a smooth extension across the inner boundary is $e^{-1/\delta}\theta(x_1/\sqrt\delta)$, where $\theta$ is smooth, zero on $(-\infty,-1]$ and one on $[1,\infty)$. Each derivative is $O(\delta^{-N}e^{-1/\delta})$ for some $N$, giving smoothness across $\delta=0$ by extension by zero.

	Fix $|e|=1$ in $\R^{n-1}$ and choose a smooth cutoff $\chi$ equal to one near $(0,e)$ and supported in a small neighborhood of $(0,e)$ disjoint from $\Gamma$. Extend the metric as the Euclidean metric near $M$ and put $F_s(x)=x+s\chi(x)e_1$, where $e_1$ points along the $x_1$-axis. Take $J_2(x,s,p)=(1+\sigma_*(x)|p|^2)p^\sharp$. With the notation of \eqref{eq:factorgraph}, define
	\[
	J_1(x,s,p)=\rho(1+p(V_0))R^{-1}E^{-1}
	(1+\sigma_*(x)|q|^2)q^\sharp,\quad q=\frac{E^{-t}p}{1+p(V_0)}.
	\]
	In \eqref{eq:factorgraph} we have replaced $\sigma_*(F_s(x))$ by $\sigma_*(x)$. Here $E=\Id+s e_1\otimes d\chi$ and $V_0=\chi e_1/(1+s\partial_1\chi)$. For small $|s|+|p|$, $\det E=1+s\partial_1\chi$ and $\det R=1+p(V_0)$ exceed $1/2$ uniformly on $M$. Both $J_j$ are real analytic in $(s,p)$ on a common ball and satisfy \eqref{normal}. The linear coefficient of $J_1$ in $p$ is $\rho E^{-1}E^{-t}$, so $D_pJ_j(x,s,0)$ are symmetric. By compactness, on a smaller ball $\xi(D_pJ_j(x,s,p)[\xi])\ge|\xi|^2/2$ for $j=1,2$.

	For a small solution $u$ of the equation for $J_1$, each map $x\mapsto F_{\tau u(x)}(x)$, $0\le\tau\le1$, is a diffeomorphism of $M$ fixing $\partial M$ by the proof of Proposition~\ref{prop:exact}. The horizontal path from $x$ to $F_{u(x)}(x)$ lies in $M$, so $\sigma_*(F_{u(x)}(x))=\sigma_*(x)$. Along $u$ we have $J_1=J_2^F$. The change of variables in \eqref{eq:change} gives identical measurements.

	Suppose \eqref{simple} holds for $|s|+|p|<r_0$ with $r_0>0$ independent of $x\in M^\circ$, a smooth ambient family $\widetilde F$ fixing $\Gamma$ with $\widetilde F_0=\Id$, and any smooth extension of $J_2$. For each $x\in M^\circ$ we have $\sigma_*(F_s(x))=\sigma_*(x)$ for sufficiently small $|s|$, so $t_3(J_2^F)=t_3J_1$ on $M$ by continuity. Symmetrizing the derivative in $p$ eliminates the skew term $Kp$. Applying \eqref{eq:recF} in the proof of Theorem~\ref{thm:finite} with $N=3$ gives $\partial_s^k\widetilde F(x,0)=\partial_s^k F(x,0)$ for $k=1,2$. Taylor's formula gives $\widetilde F_s=F_s+O(|s|^3)$ uniformly on $M$. For $x_\tau=(-2\tau,\sqrt{1-\tau^2}\,e)$ and $s=4\tau$ we have
	\[
		\widetilde F_s(x_\tau)=(2\tau,\sqrt{1-\tau^2}\,e)+O(\tau^3).
	\]
	The squared radius is $1+3\tau^2+O(\tau^3)$ and the squared length of the last $n-1$ coordinates is $1-\tau^2+O(\tau^3)$. In particular $\widetilde F_s(x_\tau)\in M^\circ$ and $\sigma_*(\widetilde F_s(x_\tau))>0$ for small $\tau>0$.

	At $(x_\tau,s)$ let $E=d_x\widetilde F$ and $V_0=E^{-1}\partial_s\widetilde F$. Since $n\ge3$, choose a unit covector $\xi$ annihilating $e_1$ and $V_0$. Take $p=b\xi$ for small $b$. Since $\chi=1$ near $x_\tau$, $\sigma_*(x_\tau)=0$ and $\xi(K\xi)=0$, we have $\xi(J_1+Kp)=b$. Using $\xi\circ(\Id+V_0\otimes p)^{-1}=\xi$ in \eqref{eq:factorgraph}, we obtain from \eqref{simple}
	\[
	b=(\det E)b|E^{-t}\xi|^2(1+b^2\sigma_*(\widetilde F_s(x_\tau))|E^{-t}\xi|^2).
	\]
	The cubic coefficient on the right is strictly positive, a contradiction.

	\section{Applications}\label{sec:applications}

	\subsection{Minimal graphs}\label{sec:minimal}

	In $(M\times\R,h+\varphi^2\,dt^2)$ the graph of $u$ has induced metric $h+\varphi^2du\otimes du$ and area $\int_M(1+\varphi^2|du|_h^2)^{1/2}\,dV_h$. Denote the area by $\mathscr A(f)$ when $u$ is the small solution of
	\begin{equation}\label{eq:minimalgraph}
		\begin{cases}
			\displaystyle\Div_h\Big(\frac{\varphi^2\nabla_h u}{\sqrt{1+\varphi^2|du|_h^2}}\Big)=0 & \text{in }M^\circ,\\[6pt]
			u=f & \text{on }\partial M.
		\end{cases}
	\end{equation}

	\begin{corollary}\label{cor:minimal}
		For $j=1,2$, let $(M_j,h_j)$ be smooth compact connected Riemannian manifolds of dimension $n\ge3$ with smooth nonempty boundaries and let $\varphi_j>0$ be smooth. With $\Gamma_j$ and $\iota$ as in Theorem~\ref{thm:current}, suppose that for $k=2,4$ and all $f_1,\ldots,f_k\in C_c^\infty(\Gamma_1)$,
		\[
		D^k\mathscr A_1(0)[f_1,\ldots,f_k]=D^k\mathscr A_2(0)[f_1\circ\iota^{-1},\ldots,f_k\circ\iota^{-1}].
		\]
		Then $\iota$ extends to a diffeomorphism $\Phi:M_1\to M_2$ satisfying $\Phi^*h_2=h_1$ and $\varphi_2\circ\Phi=\varphi_1$.
	\end{corollary}

	\begin{proof}
		Put $g=\varphi^{4/(n-2)}h$ and $\varrho=\varphi^{2n/(n-2)}$. The area density is $\varrho^{-1}\sqrt{1+\varrho|du|_g^2}\,dV_g$. Since $g^{-1}dV_g=\varphi^2h^{-1}dV_h$, \eqref{eq:minimalgraph} is \eqref{pde} with $J(x,p)=p^\sharp/\sqrt{1+\varrho|p|_g^2}$, which satisfies \eqref{normal}. The linearization at zero is $\Delta_g v=0$. Oddness of $J$ in $p$ and uniqueness give $u_{-f}=-u_f$. For the $g$-harmonic extension $v$ of $f$, smooth dependence gives $u_{\tau f}=\tau v+O(\tau^3)$ in $C^1$. The remainder has zero trace, so $\int_M\langle dv,d(u_{\tau f}-\tau v)\rangle_g\dd=0$. Expanding the area gives
		\[
			\mathscr A(\tau f)-\mathscr A(0)=\frac{\tau^2}{2}\int_M |dv|_g^2\dd-\frac{\tau^4}{8}\int_M\varrho|dv|_g^4\dd+O(\tau^6).
		\]
		By polarization, \eqref{eq:linear} and \cite[Corollary~1.2(i)]{CFKU}, the second variation determines $g$ up to the isometry extending $\iota$. The fourth variation satisfies $D^4\mathscr A(0)[f,f,f,f]=-3\int_M\varrho |dv|_g^4\dd$. After pullback, polarization and Corollary~\ref{cor:higher} show that $(\varrho_1-\varrho_2)$ times the full symmetrization of $g^{-1}\otimes g^{-1}$ (the average over three pairings) vanishes. Evaluation on four copies of a unit covector gives $\varrho_1=\varrho_2$. Now $h=\varrho^{-2/n}g$ and $\varphi=\varrho^{(n-2)/(2n)}$.
	\end{proof}

	Replacing $(h,\varphi)$ by $(a^{-4/(n-2)}h,a\varphi)$ for any smooth $a>0$ leaves the second variation unchanged.

	\subsection{Recovery of \texorpdfstring{$A$ and $X$}{A and X}}\label{sec:AX}

	Consider
	\begin{equation}\label{eq:exampleAX}
		\begin{cases}
			\Div_g((1+Xu)\nabla_g u+uAdu)=0 & \text{in }M^\circ,\\
			u=f & \text{on }\partial M,
		\end{cases}
	\end{equation}
	where $A\in C^\infty(M;\Sym^2 TM)$, $X$ is a smooth vector field and $Xu=du(X)$. In the notation of Section~\ref{sec:mixed}, $A_J=A$, $\mathsf C_J[p,p]=2p(X)p^\sharp$ and $D_pJ(x,s,p)[\xi]=(1+p(X))\xi^\sharp+sA\xi+\xi(X)p^\sharp$. The derivative is nonsymmetric for linearly independent $p^\sharp,X$ and satisfies $\xi(D_pJ[\xi])\ge|\xi|_g^2/2$ whenever $|s|\|A\|_\infty+2|p|_g\|X\|_\infty\le1/2$. Since $A_J$ is symmetric, equality of the first two linearizations and \eqref{eq:gauge} give, after identifying the metrics,
	\[
	p(X_1-X_2)p^\sharp=-|p|_g^2Y.
	\]
	At each point choose a nonzero $p$ annihilating $X_1-X_2$. Then $Y=0$, so $p(X_1-X_2)=0$ for all $p$. We obtain $X_1=X_2$ and, by \eqref{eq:gauge}, $A_1=A_2$.

	\subsection{Anisotropic quasilinear conductivities}\label{sec:conductivity}

	Theorems~\ref{thm:finite} and~\ref{germ} use only small data supported in $\Gamma$. We now prescribe $r+f$ on $\partial M$, with $r\in\R$ and only $f$ supported in $\Gamma$.

	A symmetric positive definite tensor density $\sigma$ maps covectors to vector densities. Fix a Riemannian metric $g$ and write $\sigma=A\,dV_g$. For solutions of $\partial_i(\sigma^{ij}(x,u)\partial_j u)=0$, the integral $\int_M A(x,u)(du,d\psi)\dd$ vanishes for $\psi$ of zero trace and defines the boundary flux paired with $\psi|_{\partial M}$.

	\begin{corollary}\label{cor:constantA}
		Let $\mathcal I\subset\R$ be an open interval and $\sigma_j(x,s)$ be smooth symmetric positive definite tensor densities on $M_j\times \mathcal I$ in dimension $n\ge3$, with $M_j,\Gamma_j,\iota$ as in Theorem~\ref{thm:current}. For each $r\in \mathcal I$ and small $f\in C_c^\infty(\Gamma_j)$, consider the solution near $u=r$ of
		\[
		\begin{cases}
			\partial_i(\sigma_j^{i\ell}(x,u)\partial_\ell u)=0 & \text{in }M_j^\circ,\\
			u=r+f & \text{on }\partial M_j.
		\end{cases}
		\]
		Suppose the first two derivatives at $f=0$ of the flux on $\Gamma_j$ agree under $\iota$ for each $r\in\mathcal I$. Then a unique diffeomorphism $\Phi$ extending $\iota$ satisfies $\Phi^*\sigma_2(\cdot,r)=\sigma_1(\cdot,r)$ for all $r\in\mathcal I$.
	\end{corollary}

	\begin{proof}
		Define $g_{j,r}$ by $g_{j,r}^{-1}dV_{g_{j,r}}=\sigma_j(\cdot,r)$. By \eqref{eq:linear} and \cite[Corollary~1.2(i)]{CFKU}, linearization at $u=r$ gives an isometry $\Phi_r$ extending $\iota$. On $\Gamma_1$, $d\Phi_r$ agrees with $d\iota$ tangentially and maps inward unit normals to inward unit normals. The path argument in the proof of Lemma~\ref{lin}, applied to the Levi-Civita connections of $g_{1,r}$ and $g_{2,r}$, gives uniqueness of $\Phi_r$ and smooth dependence on $r$.

		Fix $r$ and pull back by $\Phi_r$. In the equation for $u-r$, both $\sigma_1(x,r+s)p/dV_{g_{1,r}}$ and $(\Phi_r^*\sigma_2)(x,r+s)p/dV_{g_{1,r}}$ satisfy \eqref{normal}. Linearity in $p$ gives $\delta\mathsf C=0$. By Corollary~\ref{cor:observable}, $\delta A=0$, or equivalently, with $\Phi_r$ held fixed,
		\[
		\partial_r\sigma_1(\cdot,r)=\Phi_r^*(\partial_r\sigma_2(\cdot,r)).
		\]
		Differentiating $\sigma_1(\cdot,r)=\Phi_r^*\sigma_2(\cdot,r)$ and subtracting the preceding identity gives $\cL_{Z_r}\sigma_1(\cdot,r)=0$, where $Z_r=(d\Phi_r)^{-1}\partial_r\Phi_r$. By \eqref{eq:b}, $Z_r$ is a Killing field. Since $\Phi_r|_{\Gamma_1}=\iota$, $Z_r|_{\Gamma_1}=0$, so $Z_r=0$ and $\Phi_r$ is constant on $\mathcal I$.
	\end{proof}

	On a smooth bounded Euclidean domain, take $\sigma=A\,dx$ with $A$ smooth, symmetric and uniformly elliptic. For $\mathcal I=\R$ and full data, Corollary~\ref{cor:constantA} proves the smooth symmetric case of the anisotropic conductivity conjecture in \cite{Sun05} for $n\ge3$.

	\section*{Statements and declarations}

	\para{Data availability statement} No datasets were generated or analyzed.

	\para{Conflict of interest} The author declares no conflict of interest.

	\para{Acknowledgments} The author is partially supported by the National Science and Technology Council (NSTC), Taiwan, under the project 113-2115-M-A49-017-MY3. The author also acknowledges financial support from the Alexander von Humboldt Foundation through the Henriette Herz Scouting Programme, hosted by Universit\"at Duisburg-Essen, Germany.

	\para{AI disclosure} The author used ChatGPT (OpenAI) for language editing and to assist in checking calculations, simplifying proofs and refining some results. The author takes full responsibility for the manuscript, including all statements and proofs.

	\bibliographystyle{amsplain}
	\begingroup
	\linespread{0.92}\selectfont
	\AddToHook{cmd/bibitem/before}{\rightskip=0pt plus 1.5em}
	\bibliography{ref}
	\endgroup

\end{document}